\documentclass[a4paper,fleqn]{cas-sc}

\usepackage[numbers]{natbib}

\usepackage{pgfplots}
\pgfplotsset{compat=newest}
\usepgfplotslibrary{colorbrewer,groupplots}
\usepackage{pdfrender}
\usepackage{adjustbox}
\usepackage{matlab-prettifier}
\usepackage{caption,subcaption}

\hypersetup{bookmarksopen=true, bookmarksopenlevel=3}

\newcommand{\PW}{{\mathrm{PW}}}
\newcommand{\IC}{{\mathbb C}}
\newcommand{\IN}{{\mathbb N}}
\newcommand{\IR}{{\mathbb R}}
\newcommand{\IS}{{\mathbb S}}
\newcommand{\ba}{{\mathbf a}}
\newcommand{\bb}{{\mathbf b}}
\newcommand{\bd}{{\mathbf d}}
\newcommand{\be}{{\mathbf e}}
\newcommand{\bn}{{\mathbf n}}
\newcommand{\bp}{{\mathbf p}}
\newcommand{\bu}{{\mathbf u}}
\newcommand{\bv}{{\mathbf v}}
\newcommand{\bw}{{\mathbf w}}
\newcommand{\bx}{{\mathbf x}}
\newcommand{\by}{{\mathbf y}}
\newcommand{\bz}{{\mathbf z}}

\newcommand{\mC}{{\mathbf C}}
\newcommand{\mD}{{\mathbf D}}
\newcommand{\mI}{{\mathbf I}}
\newcommand{\mU}{{\mathbf U}}
\newcommand{\mV}{{\mathbf V}}
\newcommand{\mSigma}{{\mathbf\Sigma}}
\newcommand{\dn}{{\partial_\bn}}
\newcommand{\dnK}{{\partial_{\bn_K}}}
\newcommand{\calA}{{\mathcal A}}
\newcommand{\calF}{{\mathcal F}}
\newcommand{\calL}{{\mathcal L}}
\newcommand{\calT}{{\mathcal T}}
\newcommand*{\jmp}[1]{[\![#1]\!]}
\newcommand*{\mvl}[1]{\{\!\!\{#1\}\!\!\}}
\newcommand{\oon}{\text{on }}
\newcommand{\Tnorm}[1]{|\!|\!|#1|\!|\!|}
\newcommand{\TDG}{_{\rm TDG}}
\newcommand{\TDGp}{_{\rm TDG^+}}
\newcommand{\GD}{{\Gamma_{\rm D}}}
\newcommand{\GN}{{\Gamma_{\rm N}}}
\newcommand{\GR}{{\Gamma_{\rm R}}}
\newcommand{\FI}{{\calF_{\rm I}}}
\newcommand{\deO}{{\partial\Omega}}
\newcommand{\deK}{{\partial K}}
\newcommand{\ovh}{{\overline{v_h}}}
\newcommand{\odnvh}{{\overline{\dn v_h}}}
\newcommand{\UW}{_{\mathrm{UW}}}
\newcommand{\test}{^{\mathrm{test}}}
\newcommand{\trial}{^{\mathrm{trial}}}
\newcommand{\prop}{_{\mathrm{prop}}}
\newcommand{\diam}{\operatorname{diam}}
\newcommand{\re}{{\mathrm e}}

\newtheorem{theorem}{Theorem}[section]
\newtheorem{remark}[theorem]{Remark}

\usepackage{bookmark}

\expandafter\def\csname __first_footerline:\endcsname{ % Remove Elvesier
  {\small\sffamily\csname __short_authors:\endcsname}}

\begin{document}
\let\WriteBookmarks\relax
\def\floatpagepagefraction{1}
\def\textpagefraction{.001}
\shorttitle{Trefftz DG methods using evanescent plane waves}
\shortauthors{N. Galante, A. Moiola, E. Parolin}

\title [mode = title]{Trefftz discontinuous Galerkin methods using evanescent plane waves}                      

\author[1]{Nicola~Galante} [orcid=0009-0002-8222-7649]
\author[2]{Andrea~Moiola}[orcid=0000-0002-6251-4440]
\fnmark[1]
\author[3]{Emile~Parolin}[orcid=0000-0002-6512-7980]
\affiliation[1]{organization={POEMS, CNRS, INRIA, ENSTA, Institut Polytechnique de Paris},postcode={91120},city={Palaiseau},country={France}}
\affiliation[2]{organization={Department of Mathematics ``F.~Casorati'', University of Pavia}, addressline={Via Ferrata 5}, city={Pavia}, postcode={27100}, country={Italy}}
\affiliation[3]{organization={Sorbonne Universit\'e, Universit\'e Paris Cit\'e, CNRS, INRIA, Laboratoire Jacques-Louis Lions, LJLL, EPC ALPINES},postcode={F-75005},city={Paris},country={France}}

\fntext[fn1]{AM acknowledges the generous hospitality of ENSTA where part of the research was carried out.}

\begin{abstract}
Solutions of the Helmholtz equation are well-approximated by superpositions of propagative plane waves.
However, such approximations are notoriously numerically unstable.
Previous works advocated instead the use of evanescent plane waves (defined using a complex-valued direction vector) to obtain numerically stable approximations, but the construction of effective discrete spaces is
a difficult task.

We design a new family of discrete spaces, spanned by propagative and evanescent plane waves, that are extremely simple to generate and use in numerical codes. 
When used in conjunction with standard Trefftz discontinuous Galerkin formulations and simple oversampling and elementwise regularization techniques, these spaces lead to approximations of general Helmholtz solutions that are very accurate, stable in computer arithmetic, and effective for large frequencies.
We also show similar results for the conforming partition of unity method.
\end{abstract}

\begin{keywords}
Helmholtz equation \sep
Evanescent plane waves \sep
Trefftz discontinuous Galerkin \sep
Ultra-weak variational formulation \sep
Numerical stability \sep
Partition of unity method
\end{keywords}

\maketitle

\section{Introduction}\label{s:Intro}

\subsection{Trefftz methods for the Helmholtz equation}\label{s:IntroTrefftz}
At the 1926 International Congress of Applied Mechanics in Z\"urich, Erich Trefftz introduced a method for approximating the solution of a Laplace boundary value problem (BVP) using piecewise-harmonic functions \cite{Trefftz1926}.
In his words\footnote{Translated in \cite{Maunder2003} from the German original \cite{Trefftz1926}: 
\emph{\ldots
wir die L\"osung nicht wie bei Ritz durch Funktionen approximieren, welche den Randbedingungen gen\"ugen, aber die Differentialgleichung nicht erf\"ullen, sondern solche Funktionen nehmen, welche die Differentialgleichung befriedigen, aber nicht die Randbedingungen}.}:
\begin{quotation}
Instead of using trial functions
that satisfy the boundary conditions
but violate the differential equation,
we approximate the solution by selecting functions
that violate the boundary conditions
but satisfy the differential equation.
\end{quotation}
A century later, Trefftz methods encompass a broad range of numerical schemes for linear PDEs, in which discrete approximation spaces consist of piecewise solutions of the governing equation.
They are widely used to simulate wave propagation problems, particularly for the Helmholtz equation
\begin{equation}\label{eq:Helmholtz}
-\Delta u-\kappa^2u=0
\end{equation}
in a subdomain of $\IR^n$.
Helmholtz solutions $u$ describe the space patterns of time-harmonic solutions
$U(\bx,t)=\Re(u(\bx)\mathrm{e}^{-\imath\omega t})$ 
of the acoustic wave equation $c^{-2}\partial_t^2 U-\Delta U=0$.
The wavenumber $\kappa>0$ depends on the wave speed $c$ and the angular frequency $\omega$ as $\kappa=\frac\omega c$.
See \cite{TrefftzSurvey} for a survey of Trefftz methods applied to the Helmholtz equation and numerous references.

Whereas classical finite element (FEM) and discontinuous Galerkin (DG) methods typically use piecewise polynomials, Trefftz methods for the Helmholtz equation require non-polynomial basis functions, since the only polynomial solution of \eqref{eq:Helmholtz} is the constant zero.
Commonly chosen Trefftz basis functions for \eqref{eq:Helmholtz} (e.g.\ \cite{CED98,HiMoPe11,HMK02}) are propagative plane waves (PPWs):
\begin{equation}\label{eq:PPW} 
\bx\mapsto \re^{\imath\kappa\bd\cdot\bx} \quad\text{with}\quad \bd\in\IS^{n-1}:=\{\bv\in\IR^n: |\bv|=1\}.
\end{equation}
Linear combinations of PPWs with different propagation directions approximate general Helmholtz solutions with fast convergence rates \cite{MoHiPe11}. However, PPW-based Trefftz implementations are known to suffer from severe numerical instabilities in finite-precision arithmetic.

\subsection{The approximation by propagative plane waves is numerically unstable}

The numerical instabilities of PPW-based Trefftz methods have been investigated from several point of views, with proposed remedies focusing primarily on the near-linear dependence of the PPWs, the ill-conditioning of the resulting linear systems, and the use of linear algebra techniques (e.g. \cite[\S4.2]{HMK02}, \cite{BaBeDiTo2021}, \cite{Coyle2025}, \cite[\S4.3]{TrefftzSurvey}).

Here, we adopt a different perspective, inspired by \cite{Adcock2019,Adcock2020}. The following theorem presents the negative result established in \cite[Lemma~4.2]{Parolin2023} (2D) and \cite[Lemma~4.4]{Galante2025} (3D).

\begin{theorem}\label{thm:PPW}
Let $B$ be the unit ball in $\IR^n$, $n\in\{2,3\}$, and $\kappa>0$.
Take any target relative accuracy $0<\delta<1$ and any large threshold value $M>1$.
Then, there exists $u\in C^\infty(\IR^n)$, solution of the Helmholtz equation \eqref{eq:Helmholtz} on $\IR^n$, normalized as $\|u\|_{H^1(B)}=1$, such that, if $u$ is approximable by a linear combination of a finite number of PPWs \eqref{eq:PPW} with accuracy $\delta$, i.e.
\begin{equation*}
\bigg\|\bx \mapsto u(\bx)-\sum_{p=1}^Pa_p \re^{\imath\kappa\bd_p\cdot\bx}\bigg\|_{H^1(B)} 
\le \delta
\qquad \text{for some }P\in\IN,\ 
\ba=(a_{p})_{p=1}^{P}\in\IC^P,\ 
\{\bd_p\}_{p=1}^P\subset\IS^{n-1},
\end{equation*}
then the \(\ell^{1}\)-norm of the coefficient vector\footnote{The 
$\ell^{1}$-norm in Theorem~\ref{thm:PPW}, as opposed to the Euclidean norm, allows to avoid the dimension-dependent normalization of the plane waves
in~\cite[Lemma~4.2]{Parolin2023} and \cite[Lemma~4.4]{Galante2025}.}
is larger than $M$, i.e.
$\|\ba\|_{\ell^{1}} = \sum_{p=1}^{P} |a_{p}|\ge M$.
\end{theorem}
Functions $u$ exhibiting these undesirable properties are high-index circular or spherical waves.
The $H^1(B)$ norm in the statement could be replaced by any finite-order Sobolev norm.

Theorem~\ref{thm:PPW} establishes that, for certain Helmholtz solutions, achieving high approximation accuracy with PPWs necessarily entails huge coefficients. 
If the approximation target is a function $u$ as in the theorem, with sufficiently large $M$ (e.g.\ exceeding the reciprocal of machine precision), then numerical cancellation becomes unavoidable, precluding a stable representation of the PPW approximation in floating-point arithmetic.
This is the fundamental issue underlying all PPW-Trefftz instabilities.
No linear algebra technique, such as preconditioning or matrix decompositions, can help find an approximation that can be stably represented in floating-point arithmetic if no such approximation exists. Nor can increasing the number $P$ of degrees of freedom (DOF) resolve the issue, since the theorem holds for every $P\in\IN$.
We recall that \cite{Adcock2019,Adcock2020} show that, roughly speaking, stable numerical approximations in machine arithmetic are possible if small-coefficient approximation exists.

Theorem~\ref{thm:PPW} states that, for \textit{some} Helmholtz solutions (the ``evanescent modes''), accurate approximation by PPWs necessarily requires large coefficients. This does not preclude stable PPW approximation of other Helmholtz solutions, as witnessed by the numerous successful applications of Trefftz methods \cite{TrefftzSurvey}.

\subsection{A stable EPW-based Trefftz-DG method}

\subsubsection{New local discrete EPW spaces}

In our previous papers \cite{Parolin2023,Galante2025} and in the Master thesis~\cite{Robert2024}, it was proposed to remedy the instability of PPW-based Trefftz methods using as basis functions evanescent plane waves (EPWs): exponential Helmholtz solutions in the form \eqref{eq:PPW} with complex-valued vector $\bd$ (see \S~\ref{s:EPWs}).
In \cite{Parolin2023,Galante2025}, discrete EPW spaces constructed using Christoffel sampling  \cite{Cohen2017} were introduced and studied numerically.

The main contribution of the present paper is the design of a new family of discrete spaces, denoted $T_P(K)$, spanned by PPWs and EPWs that \emph{(i)} approximate general Helmholtz solutions accurately and efficiently, \emph{(ii)} are stable in computer arithmetic, and \emph{(iii)} are extremely simple to implement.

A $P$-dimensional discrete space $T_P(K)$ is defined on a bounded domain $K\subset\IR^n$ and spanned by $P$ plane waves.
Each plane wave is identified by three quantities \eqref{eq:PEEta}: its propagation direction $\bp$, its evanescence direction $\be$ (undefined for PPWs), and its evanescence strength $\eta\ge0$ (i.e.~the exponential decay rate, $\eta=0$ for PPWs).
While the directions $\bp$ and $\be$ are taken uniformly on the unit sphere (but orthogonal to one another, see the rule \eqref{eq:epw_direction_sampling}) the selection of the basis EPW evanescence strengths $\eta$ is by no means obvious.
We propose in formula \eqref{eq:ev_strength_sampling} a distribution of evanescence strengths that is much simpler to understand and to implement than the Christoffel-sampling recipe proposed in \cite{Parolin2023,Galante2025}.
In practice (see \S~\ref{s:Sampling}), the EPW basis is computed first by generating $P$ uniformly distributed points in the parameter domain $(0,1)^{n+1}$, either in random, quasi-random, or deterministic way, and then by mapping these values to the EPW parameters.
The basis contains at most a given number $P\prop$ of PPWs (depending on the domain size and the wavenumber, see \eqref{eq:Pprop}) and $P-P\prop$ EPWs whose maximal evanescence strength increases with the space dimension~$P$.

In \S~\ref{s:NumericsApprox} we demonstrate numerically that the space $T_P(K)$ can approximate smooth, near-singular and singular Helmholtz solutions on a triangle and on a tetrahedron to very high accuracy.
On the contrary, for near-singular and singular functions, PPWs alone cannot achieve the same accuracy, independently of the number of basis functions used.
This is closely related to the result of Theorem~\ref{thm:PPW}: the non-existence of bounded-coefficient PPW linear combinations that approximate the target function gives numerical instability and forbids any accurate approximation in computer arithmetic.

\subsubsection{Regularized oversampled Trefftz-DG/UWVF with EPWs}

We then take $K$ as an element of a polytopal mesh $\calT$ and use $\prod_{K\in\calT}T_P(K)$ as discrete space to solve BVPs.
Mesh element can be arbitrary polytopes; a key assumption for the effectiveness
of the discrete spaces proposed is that each mesh cell is convex, see
Remark~\ref{rem:Convex}.
In \S~\ref{s:Galerkin} we describe the Trefftz discontinuous Galerkin (Trefftz-DG, see \eqref{eq:TDG}) method and the Ultra-weak variational formulation (UWVF, see \eqref{eq:UWVF}) for general mixed (Dirichlet, Neumann, Robin) Helmholtz BVPs with piecewise-constant coefficients \eqref{eq:BVP}, extending
\cite{CED98,HMK02,BUM08,GHP09,HiMoPe11,TrefftzSurvey,BaBeDiTo2021,Barucq2024}.
We also summarize the Trefftz-DG theoretical properties (consistency, continuity, coercivity, quasi-optimality, see \eqref{eq:QO}) and clarify the relation between Trefftz-DG and UWVF for a general range of parameters (see \eqref{eq:ParamTDGUWVF}).

The EPW spaces \eqref{eq:EPW_space} contain bounded-coefficient representations of singular Helmholtz solutions, but still suffer from numerical redundancy.
Thus, in accordance to the theory developed in \cite{Adcock2019,Adcock2020} and similarly to \cite{BaBeDiTo2021}, in \S~\ref{s:SVD} we propose an oversampled and regularized implementation of the UWVF.
Here, ``oversampled'' means that, on each mesh element, the EPW test space is slightly larger than the EPW trial space.
``Regularized'' means that we compute the truncated SVD of a local matrix $\mathbf D_K$ for each mesh element $K$ and we use it to solve local systems via the truncated pseudo-inverse $\mathbf D_{K,\epsilon}^\dagger$, for a regularization parameter $\epsilon$.
We stress that the SVD is applied elementwise: it is inexpensive, its total cost scales only linearly in the number of mesh elements, and it can be computed in parallel for each cell independently.

In \S~\ref{s:Numerics} we solve Helmholtz problems on simplicial meshes in both 2D and 3D using the Trefftz-DG formulation.\footnote{MATLAB and \texttt{Julia} implementations are available at \url{https://github.com/Nicola-Galante/EPW-Trefftz-DG}} 
Conforming approximations enabled by the partition-of-unity
method (PUM)~\cite{Melenk1996,Babuska1997} are also presented in \S~\ref{s:PUM}.
Cases with analytic solutions as well as scattering problems are considered.
We empirically observe the effectiveness of the discrete EPW spaces: they
are able to reach arbitrary accuracy, in contrast to standard PPW spaces whose convergence inevitably stalls due to numerical instability.
In 2D, we also compare the Trefftz approach against Lagrange finite elements
approximations (for fixed polynomial degree).
Our numerical results highlight that EPW spaces vastly outperform polynomial spaces in terms of DOF number to reach a given accuracy, in particular at high frequency.
In all 2D examples considered, increasing the DOF number proportionally to the wavenumber is sufficient to reduce the error (Figure~\ref{fig:vsk}).
We also show the numerical solution of a 2D scattering problem on a domain more than a thousand wavelength wide, computed with moderate effort (Figure~\ref{fig:scattering_big}).

The notation used in the paper is collected in Table~\ref{t:Notation}.

%=====================================================================================================
\section{Plane wave approximation space}

\subsection{Evanescent plane waves}
\label{s:EPWs}

Let \(n \in \{2,3\}\) be the dimension of the ambient space.
We define a plane wave $w\in C^\infty(\IR^n)$~as
\begin{equation*}
    w(\bx) = {\rm e}^{\imath \kappa \bd \cdot \bx},
    \quad\text{with}\quad
    \bd \in \IC^n.
\end{equation*}
A plane wave solves the Helmholtz equation \eqref{eq:Helmholtz} if the vector $\bd=(d_{j})_{j=1}^n$ satisfies the following condition:
\begin{equation*}
(-\Delta-\kappa^2) w=0 
\quad\iff\quad
\bd \cdot \bd = \sum_{j=1}^nd_j^2 = 1
\quad\iff\quad
    \begin{cases}
        |\Re(\bd)|^2 - |\Im(\bd)|^2 = 1,\\
        \Re(\bd) \cdot \Im(\bd) = 0.
    \end{cases}
\end{equation*}
Hence, $\Re (\bf d)$ is required to have a modulus larger or equal to 1, and $\Im (\bf d)$ must lie on the $(n-2)$-dimensional circle
of radius $(|\Re (\bd)|^2-1)^{1/2}$ in the hyperplane orthogonal to $\Re (\bf d)$.
This prompts us to introduce the following notations:
\begin{equation}\label{eq:PEEta}
\begin{aligned}
    & \text{Propagation direction} & \mathbf{p}&:=\Re\left(\mathbf{d}\right)/\left|\Re\left(\mathbf{d}\right)\right|\in\mathbb{S}^{n-1},\\
    & \text{Evanescence direction} & \mathbf{e}&:=\Im\left(\mathbf{d}\right)/\left|\Im\left(\mathbf{d}\right)\right|\in\mathbb{S}^{n-1}\cap\{\mathbf{v}\in\mathbb{R}^{n}:\mathbf{v}\cdot \mathbf{p}=0\},\\
    & \text{Evanescence strength} & \eta&:=\left|\Im\left(\mathbf{d}\right)\right|\in [0,+\infty);
\end{aligned}
\end{equation}
see Figure~\ref{fig:Vectors}.
For convenience, we also introduce a second measure of the evanescence strength:
\begin{equation*}
    \zeta := {|\Re(\bd)|} = \sqrt{1+\eta^{2}} \in [1,+\infty).
\end{equation*}
The direction vector \(\bd=\zeta\bp+\imath\eta\be\) is fully characterized by 
\begin{equation*}
    \by := (\bp, \be, \eta)\in
    Y :=\big\{(\bp, \be, \eta)\in \IS^{n-1} \times\IS^{n-1} \times [0,+\infty):\; \be\cdot\bp=0\big\},
\end{equation*}
and thus the plane wave corresponding to $\by\in Y$ is
\begin{equation}\label{eq:EPW}
\PW_\by(\bx) :=  \re^{\imath \kappa \zeta \bp \cdot \bx}  \re^{-\kappa \eta  \be \cdot \bx}.
\end{equation}

If $\eta>0$, then $\PW_\by$ is called \textit{evanescent plane wave} (EPW). It oscillates with apparent wavenumber $\zeta\kappa > \kappa$ in the propagation direction $\bp$, and decays exponentially with rate $\kappa \eta$ in the orthogonal direction $\be$.
If $\eta=0$, then $\Im(\bd)=\mathbf0$, the evanescence direction $\be$ is not defined, and $|\PW_\by(\bx)|=1$ for all $\bx\in\IR^n$.
In this case we call $\PW_{(\bp,\bullet,0)}$ a \textit{propagative plane wave} (PPW).

\begin{remark}[Previous uses of EPWs in Trefftz methods]\label{rem:Literature}
Evanescent plane waves have already been used as Trefftz basis functions.

A major inspiration for our work is the ``wave-based method'' (WBM, see e.g.\ the survey \cite{Deckers2014} and references therein), which has been developed in the context of vibro-acoustic engineering.
The WBM systematically uses spaces of PPWs and EPWs selected from separation of variables on a rectangle or parallelepiped enclosing the mesh element.
This recipe allows to select a local number of PPW comparable to ours (see $P\prop$ in \eqref{eq:Pprop}), but suffers from instabilities when the analytic extension of the target function is singular in the enclosing box; see \cite[\S~6.2]{HuybrechsOlteanu2019}.

The UWVF with discrete spaces including EPWs has been described in \cite{LHM13} (see in particular eq.~(13) therein) in the context of acoustic fluid interfaces.
A similar discrete space had been used before in the ``discontinuous enrichment method'' (DEM), see \cite{TZF08,MTF08}.
In \cite{LML14} the UWVF is enriched in some elements with two EPWs.
In the ``variational theory of complex rays'' (VTCR), EPWs are used as basis functions associated to edges and corners \cite{RLK13} to approximate the vibrations of Kirchhoff--Love plates, modelled by a fourth-order time-harmonic PDE.
In \cite[\S~3.2.2]{ChLaMoTr2017}, a PUM scheme is enriched with two EPWs aligned to a side of the domain.
An $H^1$-conforming Trefftz method with PPW and EPWs on a structured grid is proposed in \cite{GalantePhD,GalanteDespresParolin}.
In quantum mechanics, EPW spaces adapted to the domain were used in \cite{Vergini1995} and \cite[\S~6.1.3, App.~J]{Barnett2000} to approximate quantum billiards, i.e.\ Laplace--Dirichlet eigenproblems.
\end{remark}

\subsection{Plane-wave selection recipe}
\label{s:Recipe}

Given a DOF budget $P \in \IN$, we construct a $P$-dimensional EPW-based Trefftz space $T_P(K)$ on a bounded polytopal domain $K \subset \IR^n$ (representing a mesh element in \S~\ref{s:Galerkin}). To this end, we select $P$ parameter triplets $\by_p = (\bp_p, \be_p, \eta_p) \in Y$, $p = 1, \dots, P$, each defining a plane wave, namely $\PW_{\by_p}$.

\begin{figure}\centering
\begin{tikzpicture}[scale=1.5]
\draw[thick,black] (0,0) circle (1);
\begin{scope}[rotate=-40]  
  \draw[red] (0,0) -- (0,1);
  \fill[red] (0,1) circle(1.5pt) node[anchor=west]{$\bp$};
  \draw[blue](0,0)--(1,0);
  \fill[blue] (1,0) circle(1.5pt) node[anchor=west]{$\be$};
  \fill[blue] (-1,0) circle(1.5pt);
\end{scope}
\fill[black] (0,0) circle (1pt);
\draw[black](-.85,-.85)node{$\IS^1$};
\end{tikzpicture}
\hspace{10mm}
\begin{tikzpicture}[scale=1.5]
\shade[ball color = gray!10, opacity = 0.85] (0,0) circle (1);
\draw[thick,black] (0,0) circle (1);
\begin{scope}[rotate=35]  
  \draw[dashed, thick, blue](1,0)  arc (0:180:{1} and {0.45}); 
  \draw[thick, blue]        (-1,0) arc (180:360:{1} and {0.45});
  \draw[red] (0,0) -- (0,1);
  \fill[red] (0,1) circle(1.5pt) node[anchor=east]{$\bp$};
  \draw[blue,fill=blue](0,0)--({cos(50)},{-0.45*sin(50)}) circle(1.5pt) node[anchor=west]{$\be$};
\end{scope}
\fill[black] (0,0) circle (1pt);
\draw[black](-.85,-.85)node{$\IS^2$};
\end{tikzpicture}
\caption{The vectors $\bp$ and $\be$ in \eqref{eq:PEEta} associated to the evanescent plane wave $\PW_\by$ in 2D (left) and 3D (right).
The propagation vector $\bp$ belongs to the unit circle $\IS^1$ in 2D and to the unit sphere $\IS^2$ in 3D.
The evanescent direction $\be$ is one of the two vectors of $\IS^1$ orthogonal to $\bp$ in 2D, and belongs to the unit circle orthogonal to $\bp$ in 3D.}
\label{fig:Vectors}
\end{figure}
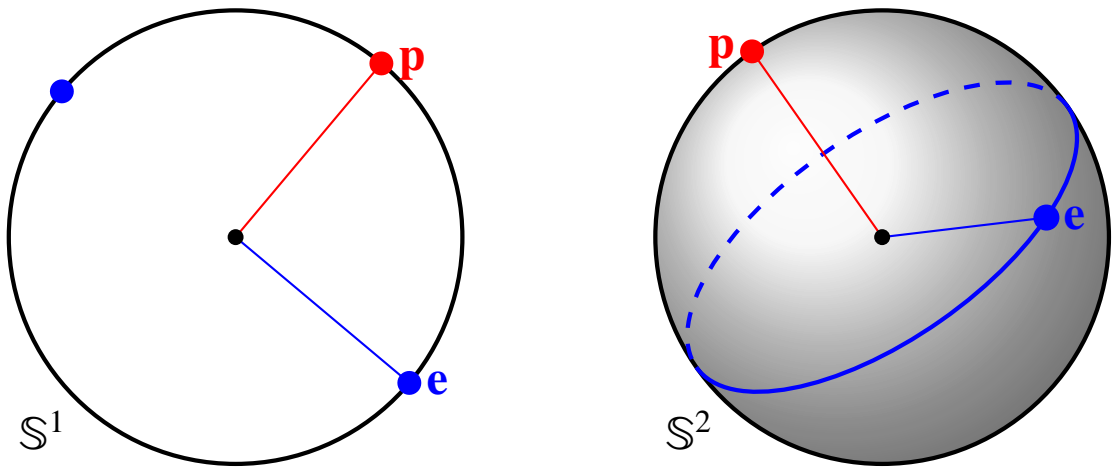

The orthogonal directions $\{\bp_p\}_{p=1}^P$ and $\{\be_p\}_{p=1}^P$ are distributed according to
\begin{equation} \label{eq:epw_direction_sampling}
\boxed{\bp_p \sim \mathcal{U}(\IS^{n-1}), \qquad \be_p \sim \mathcal{U}\left(\{ \mathbf{v} \in \IS^{n-1} : \mathbf{v} \cdot \bp_p = 0 \}\right), \qquad p = 1, \dots, P,}
\end{equation}
where $\mathcal{U}(A)$ denotes the uniform probability distribution over a manifold $A$ with respect to its
natural measure.
In particular, $\bp_p$ is sampled according to the surface Lebesgue measure on $\IS^{n-1}$, $\be_p$ in 2D according to the uniform discrete measure supported on two points, and $\be_p$ in 3D according to the 1D measure on a unit circle that depends on $\bp_p$; see Figure~\ref{fig:Vectors} and \S~\ref{s:Sampling}.

The choice of the evanescence strengths $\{\eta_p\}_{p=1}^P$ of the basis functions is less obvious, but is crucial for ensuring the approximation quality of the resulting space. Borrowing the terminology from \cite[\S~7.3]{Parolin2023} and \cite[Pag.~462]{Galante2025}, we first introduce the ``Fourier truncation level''\footnote{Loosely speaking, this corresponds to the maximal order of circular or spherical waves (Fourier--Bessel functions) that are well-approximated by this numerical recipe in the ball of the same diameter as $K$.}
\begin{equation} \label{eq:Fourier_truncation}
    L := \left(\frac P4\right)^{\frac{1}{n-1}}.
\end{equation}
The corresponding parameters $\eta_p$ and $\zeta_p$ are then set in dependence of a uniform variable $\xi_p\in(0,1)$
\begin{equation} \label{eq:ev_strength_sampling}
\boxed{
\eta_p := \sqrt{\zeta_p^2 - 1}, \qquad 
\zeta_p := \max\left\{1, \, \frac{2L}{\kappa \diam K} \xi_p^{\frac{1}{n-1}}\right\}, \qquad
\xi_p \sim \mathcal{U}(0,1), \qquad p = 1, \dots, P.
}
\end{equation}
The motivation for this choice of $\eta_p$ and $\zeta_p$ is provided by the theoretical analysis in \cite[\S~3.5.3]{GalantePhD}, which is based on a large-$\kappa$ asymptotic approximation of the Christoffel sampling algorithm in \cite{Parolin2023,Galante2025} and supported by the numerical experiments reported in \cite[\S~3.5.4]{GalantePhD}.

If $2L \le \kappa \diam K$, then $\zeta_p = 1$ for all $p = 1, \dots, P$, and all basis functions are PPWs.
In this regime, the DOF budget $P$ is small, and the entire approximation effort is devoted to the propagative components of the solution. 
Conversely, as $P$ grows, the total number of PPWs saturates approximately at
\begin{equation}\label{eq:Pprop}
    P\prop:={4\left(\frac{\kappa \diam K}{2}\right)^{n-1}},
\end{equation}
while all remaining $P - P\prop$ DOFs are assigned to EPWs.
The exponent of $\kappa\diam K$ in $P\prop$ is consistent with the number of propagative circular and spherical modes; see \cite[\S~2.1]{Parolin2023} and \cite[\S~2.2]{Galante2025}.
How close to $P\prop$ the actual number of PPWs in the $T_P(K)$ basis is depends on the
sampling used in the generation of the parameters $\by_p$.
Finally, the discrete Trefftz space on $K$ is defined as
\begin{equation} \label{eq:EPW_space}
\boxed{
T_P(K) := \operatorname{span}\left\{ \frac{\PW_{\by_p}|_K}{\|\PW_{\by_p}\|_{L^{\infty}(K)}} \right\}_{p=1}^P, \qquad \text{where}\quad \PW_{\by_p}(\bx) = \mathrm{e}^{\imath \kappa \zeta_p \bp_p \cdot \bx} \mathrm{e}^{-\kappa \eta_p \be_p \cdot \bx}.}
\end{equation}
In the following, with a slight abuse of terminology, we call the $T_P(K)$ spaces ``EPW spaces'' even if they contain both PPWs and EPWs.

The construction of the spaces $T_P(K)$ is invariant under rotations, while the domain $K$ in general is not.
A possible way to design more efficient plane-wave spaces is to select the parameters $\by_p$ depending on the shape of $K$ and is currently under investigation.

\begin{remark}[Parameter tuning]\label{rem:cparameter}
    More generally, in \eqref{eq:Fourier_truncation}, the value of $L$ could be set as 
    ${(P/c)}^{{1}/(n-1)}$
    for some $c>0$,
    leading to $P\prop={c({\kappa \diam K}/{2})^{n-1}}$.
    The choice $c={4}$ is motivated by empirical observations,
    in particular at large wavenumber $\kappa$, which is the regime where
    Trefftz methods are efficient.
\end{remark}

\begin{remark}[EPW normalization]
Since the modulus $|\PW_{\by_p}(\bx)| = \mathrm{e}^{-\kappa \eta_p \be_p \cdot \bx}$ is a convex function, its maximum over the polytope $K$ is attained at one of its vertices; hence, $\|\PW_{\by_p}\|_{L^{\infty}(K)} = \max_{\bv \in \mathcal{V}(K)} \mathrm{e}^{-\kappa \eta_p \be_p \cdot \bv}$, where $\mathcal{V}(K)$ denotes the set of vertices of $K$.
To avoid floating-point overflow and underflow due to the exponential in the EPW definition \eqref{eq:EPW}, and to ensure numerical stability during the evaluation in computer arithmetic, the basis functions have to be evaluated by incorporating the normalization factor directly into the exponential, namely
\begin{equation*}
    \frac{\PW_{\by_p}(\bx)}{\|\PW_{\by_p}\|_{L^{\infty}(K)}} = \exp\left\{\imath \kappa \zeta_p \bp_p \cdot \bx -\kappa \eta_p \left(\be_p \cdot \bx - \min_{\bv \in \mathcal{V}(K)} \be_p \cdot \bv\right)\right\}.
\end{equation*}
\end{remark}

\begin{figure}[pos=htbp]
\centering
\begin{tabular}{@{}c@{\hspace{2mm}}c@{\hspace{2mm}}c@{}}
{\hspace*{0.066\textwidth}Strictly convex $K$} &
{\hspace*{0.020\textwidth}Convex $K$} &
{\hspace*{0.016\textwidth}Non-convex $K$}\\[0mm]
\includegraphics[width=.31\textwidth]{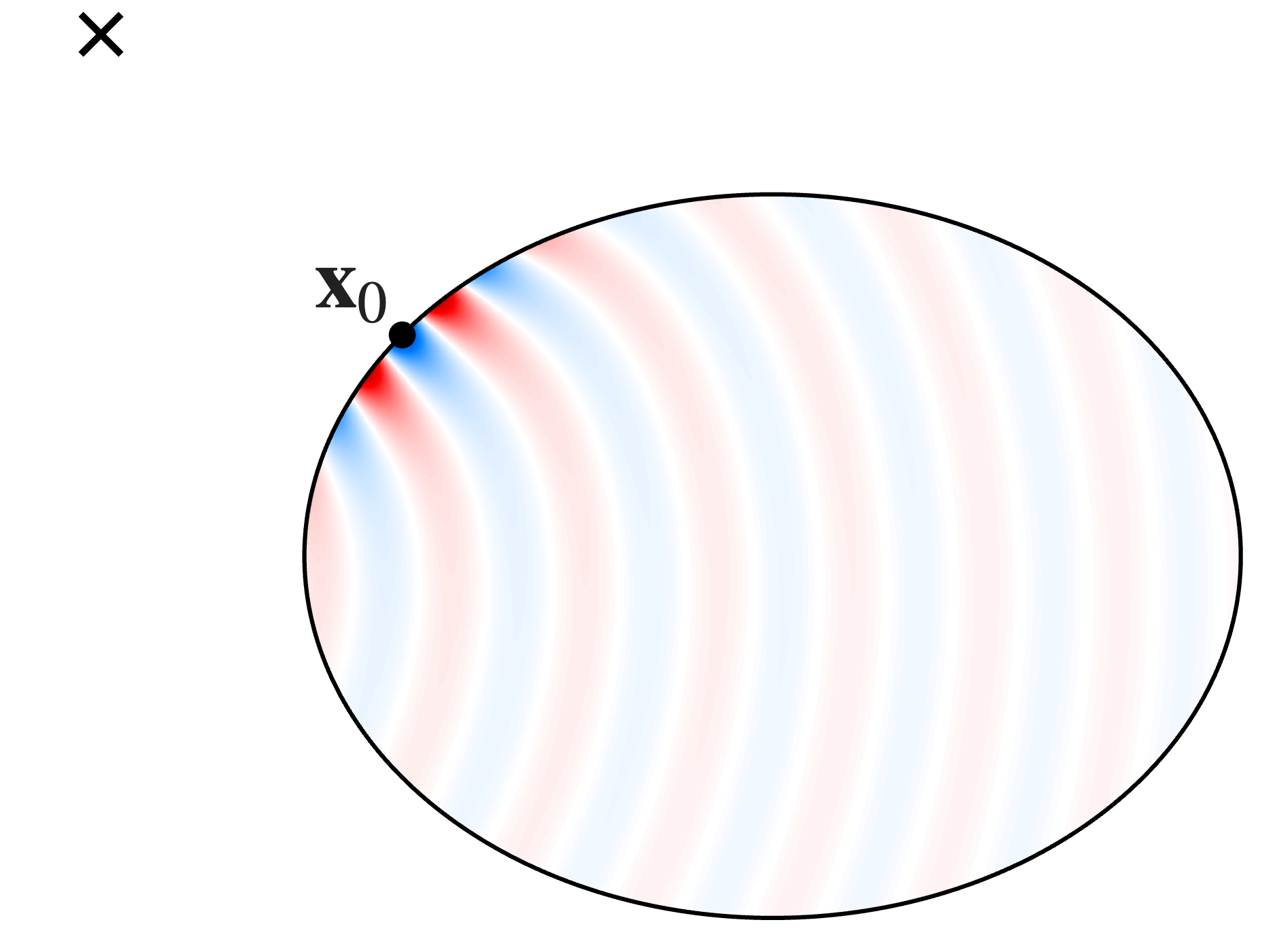} &
\includegraphics[width=.31\textwidth]{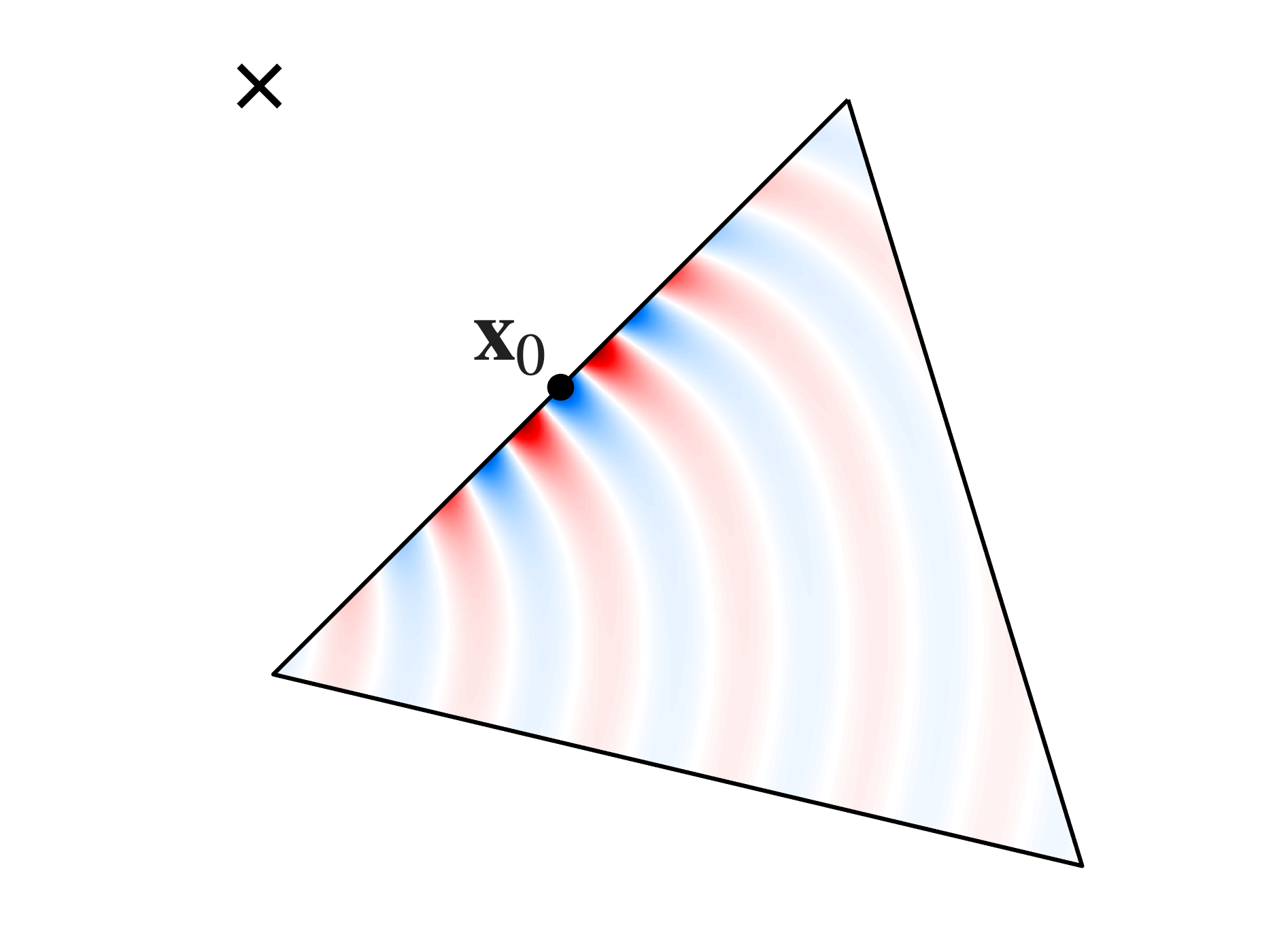} &
\includegraphics[width=.31\textwidth]{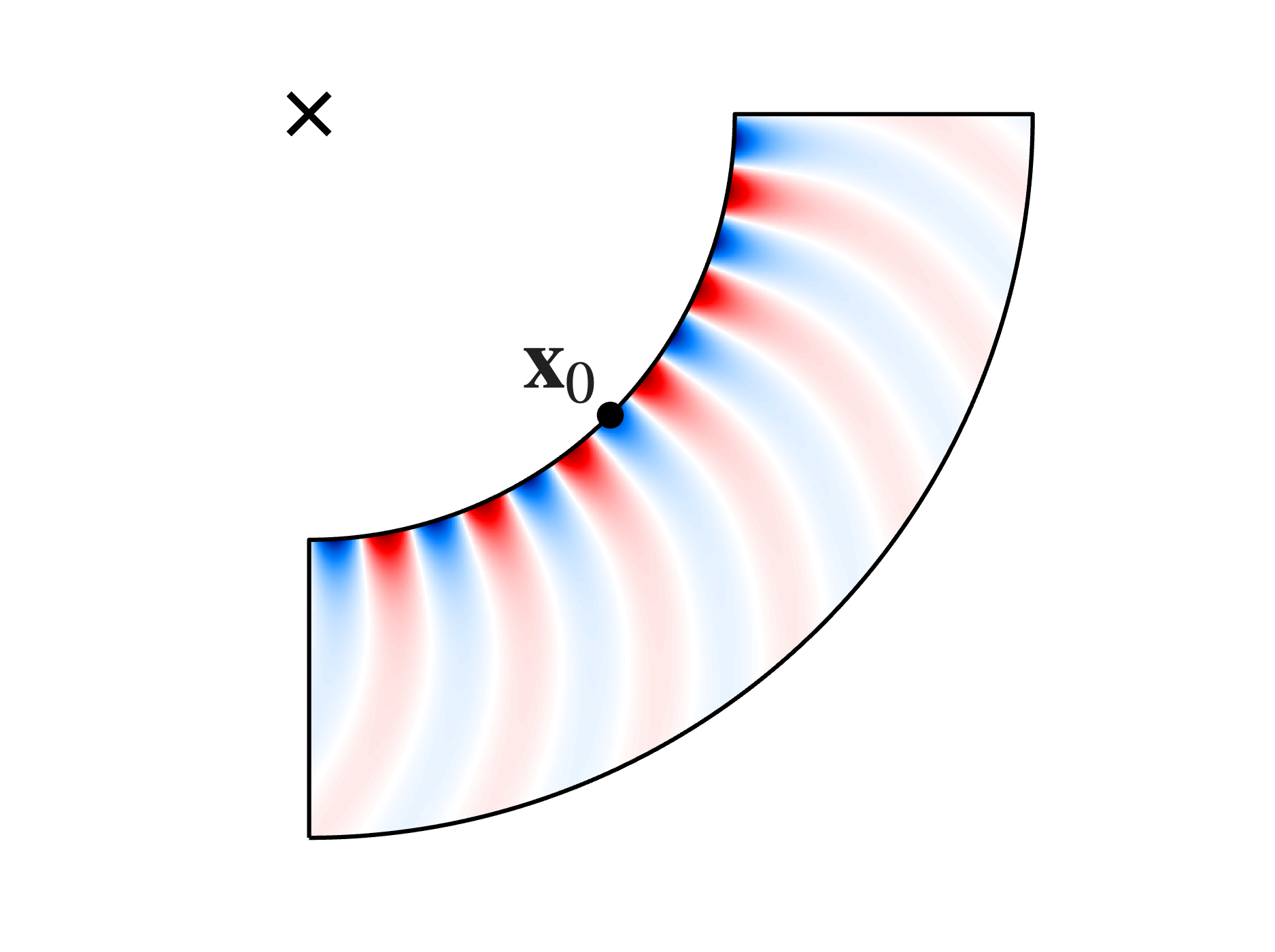}\\[-2mm]
\includegraphics[width=.31\textwidth]{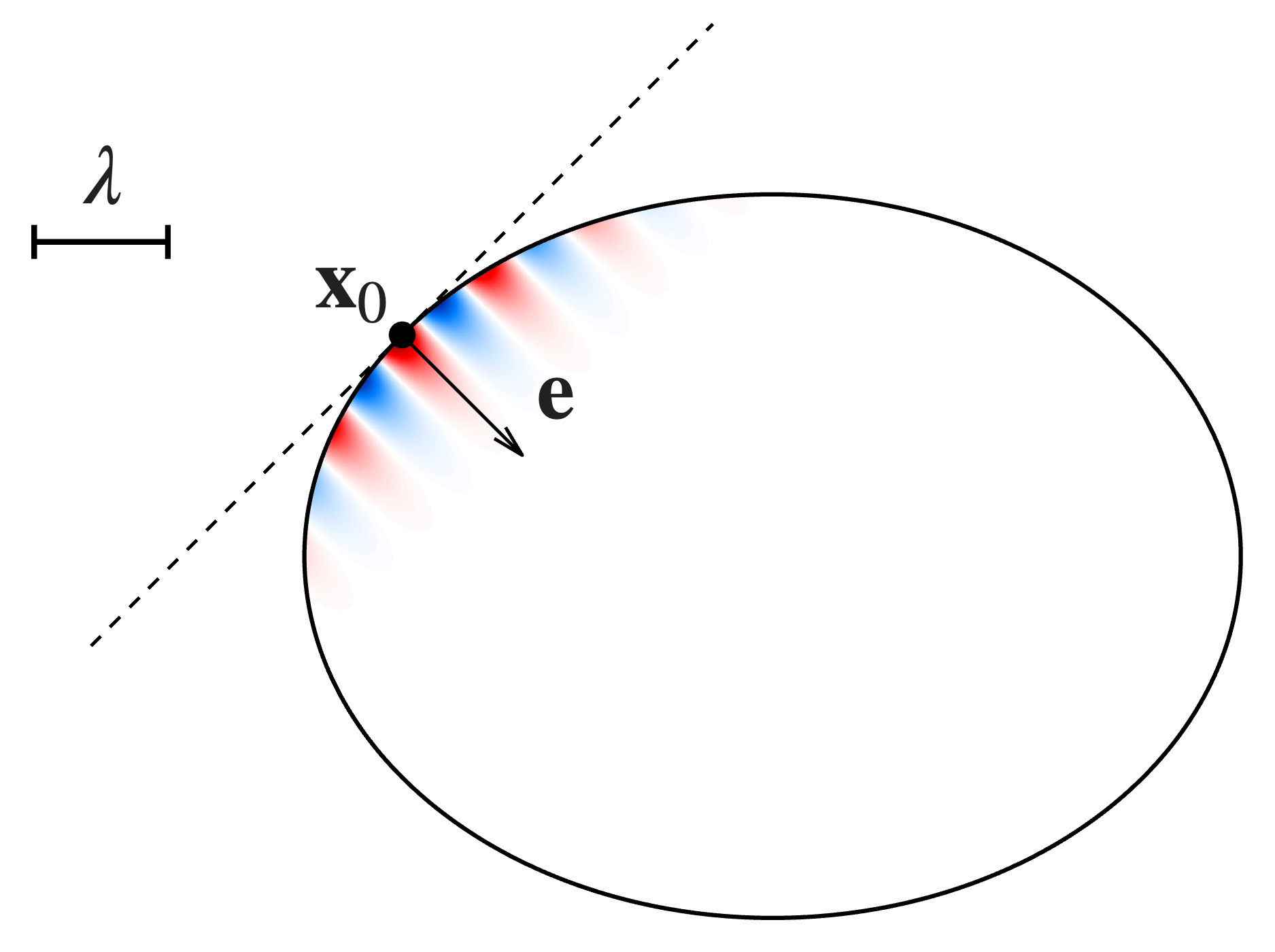} &
\includegraphics[width=.31\textwidth]{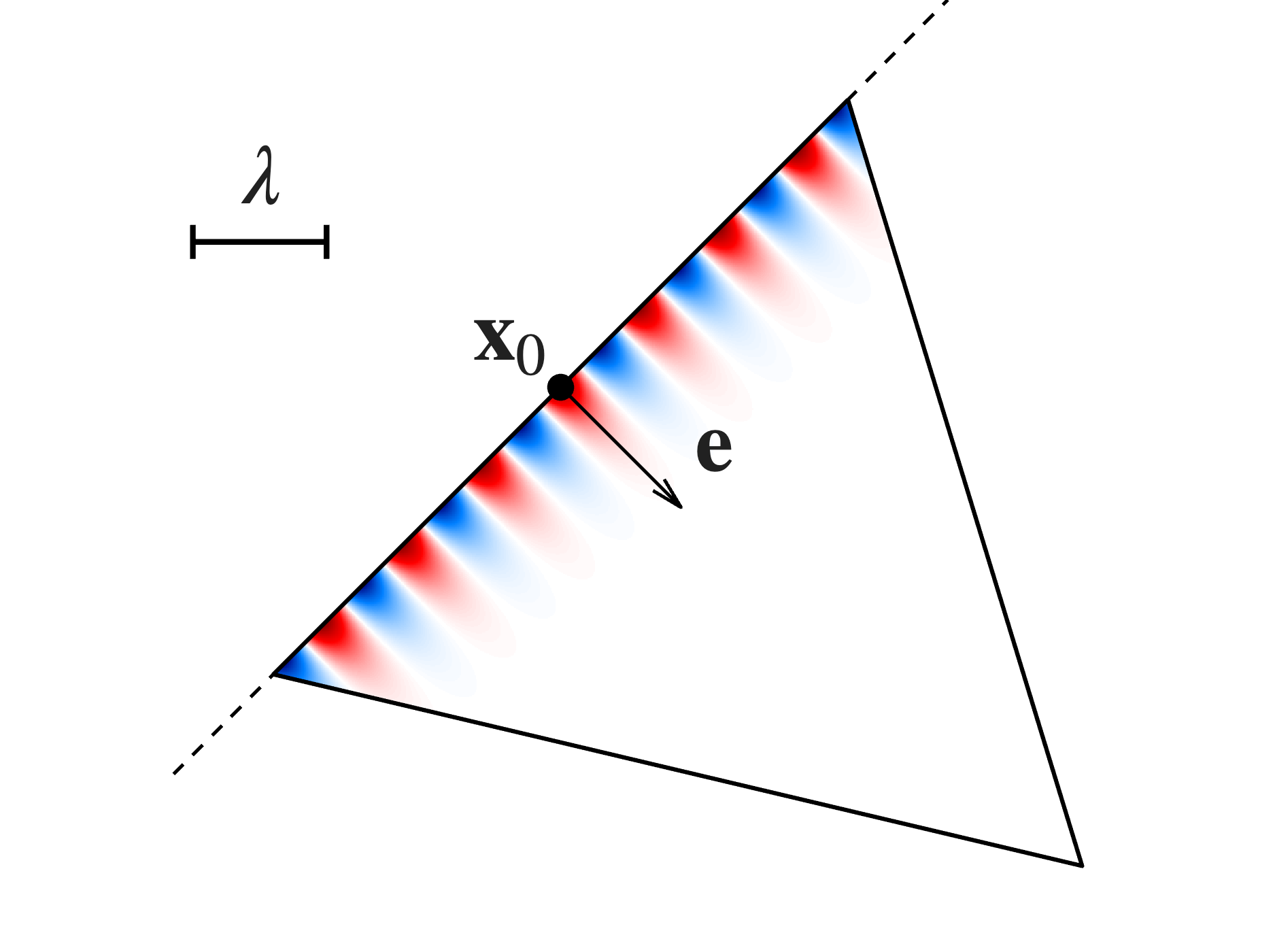} &
\includegraphics[width=.31\textwidth]{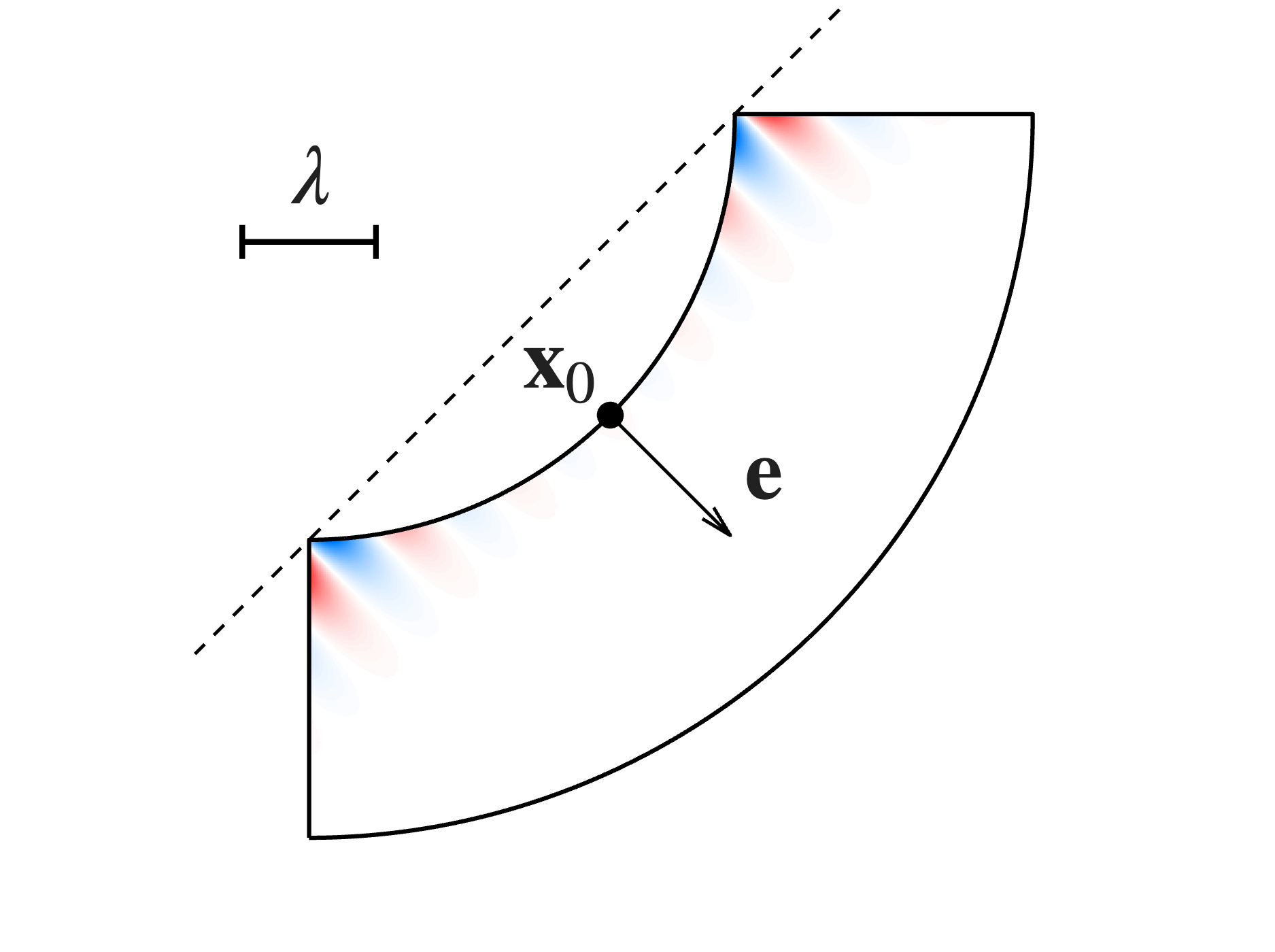}
\end{tabular}
\caption{EPWs might fail to stably approximate Helmholtz solutions on non-convex domains; see Remark~\ref{rem:Convex}.
Fourier--Hankel functions and EPWs on a strictly convex (ellipse), a convex polygonal (triangle) and a non-convex (quarter of an annulus) domain $K$.
Top: Real part of a Fourier--Hankel function centered at $\mathbf s$ ($\times$), localized near $\bx_0\in\partial K$.
Bottom: Real part of an EPW with evanescence direction $\mathbf e$, whose modulus attains its maximum over $\overline K$ on the dashed line.
The bar in the bottom row shows the wavelength $\lambda=2\pi/\kappa$ (same scale in all panels).}
\label{fig:epw_convexity}
\end{figure}

\begin{remark}[EPWs and convex elements]\label{rem:Convex}
We expect EPW approximations to be accurate and stable on convex sets $K$, but not necessarily on non-convex ones.
This statement is motivated by the following reasoning.

A first indication comes from integral representation results: on 2D convex domains with positive curvature, all sufficiently regular Helmholtz solutions ($H^s(K)$, $s>3/2$) admit representations as continuous superpositions of PPWs and EPWs with bounded densities \cite[\S~4.4]{GalantePhD}.
Conversely, any plane-wave integral representation of a Helmholtz solution on a general Lipschitz $K$ extends smoothly to the convex hull $\mathrm{conv}(K)$ \cite[Cor.~4.2.2]{GalantePhD}: 
solutions smooth in $K$ and singular in $\mathrm{conv}(K)\setminus \overline{K}$ do not admit such representations.

The role of convexity can also be understood from the behavior of EPWs near the boundary $\partial K$, which is a critical region for the approximation of Helmholtz solutions.
Consider, for instance, a Fourier--Hankel function $(r,\theta)\mapsto H^{(1)}_\ell(\kappa r)\mathrm{e}^{\imath \ell\theta}$, where $H^{(1)}_\ell$ denotes the Hankel function of the first kind of order $\ell\in\mathbb Z$ \cite[eq.~(10.2.5)]{DLMF}, and $(r,\theta)$ are polar coordinates centered at a point $\mathbf s\notin K$.
For large $|\ell|$, this solution is concentrated near the points of $\partial K$ closest to $\mathbf s$ and oscillates along $\partial K$ with an apparent wavenumber larger than $\kappa$.

PPWs are poorly suited to approximate such solutions with small coefficients: they are not localized and have an apparent wavenumber at most $\kappa$ in any given direction.
EPWs, by contrast, combine exponential decay in one direction, which allows localization near a portion of \(\partial K\), with arbitrarily rapid oscillations along it.

However, the ability of EPWs to localize near a given boundary point depends on the geometry of $K$.
Let \(\bx_0\in\partial K\) be a point near which a Helmholtz solution is concentrated.
Three cases can be distinguished (see Figure~\ref{fig:epw_convexity}):
\begin{itemize}
\item If \(K\) is strictly convex, the EPWs with $\be$ close to the inward normal at \(\bx_0\) localize near $\bx_0$ and have apparent wavenumber \(\kappa\zeta\ge\kappa\) in the direction \(\mathbf p\), tangent to \(\partial K\) at~\(\bx_0\).

\item If $K$ is a convex polygon and $\bx_0$ lies in the interior of an edge, the EPWs with $\mathbf e$ equal to the inward normal to this edge attain their maximum along the whole edge and oscillate with apparent wavenumber \(\kappa\zeta\ge\kappa\) along it.
Solutions concentrated around $\bx_0$ may be approximated with small coefficients by linear combinations of such EPWs with different evanescence parameters, i.e.\ oscillating along the edge at different rates.
\item If $K$ is non-convex and $\bx_0$ lies on a concave portion of $\partial K$, no EPW attains its maximum over $K$ at $\bx_0$.
Hence, the normalized EPWs with large evanescence strength $\eta$ (which are those needed to reproduce oscillations faster than $\kappa$) are exponentially small in $\kappa\eta\,\mathrm{dist}(\bx_0,\partial\mathrm{conv}(K))$ near $\bx_0$: approximating solutions concentrated around $\bx_0$ inevitably requires exponentially large coefficients and cancellation, and thus an unstable expansion.
\end{itemize}
\end{remark}

\subsection{Practical sampling of EPW parameters}
\label{s:Sampling}
To generate the triplets $\mathbf{y}_p = (\bp_p, \be_p, \eta_p) \in Y$, one can
draw points $\mathbf{z}_p = (z_{p,1}, \dots, z_{p,n+1})$ from a
uniform distribution over the hypercube $(0, 1)^{n+1}$ and map them to \(Y\) as follows:
\begin{itemize}
    \item In 2D: Given $\mathbf{z}_p = (z_{p,1}, z_{p,2}, z_{p,3}) \in (0, 1)^3$, set the angle $\theta_p = 2\pi z_{p,1}$, and the sign orientation $\psi_p = \operatorname{sgn}(2z_{p,2} - 1)$.
    The propagation direction $\bp_p$ is defined via standard polar coordinate $\theta_p$, and $\be_p$ is obtained by rotating $\bp_p$ by $\pi/2$ with a $\psi_p$-dependent orientation:
    \begin{equation} \label{eq:2D_dir}
        \bp_p = \begin{pmatrix} \cos\theta_p \\ \sin\theta_p \end{pmatrix}, 
        \qquad 
        \be_p = \psi_p\begin{pmatrix} -\sin\theta_p \\ \cos\theta_p \end{pmatrix}.
    \end{equation}
    The evanescence strengths $(\eta_p,\zeta_p)$ are computed as in \eqref{eq:ev_strength_sampling} with $\xi_p = z_{p,3}$.

    \item In 3D: Given $\mathbf{z}_p = (z_{p,1}, z_{p,2}, z_{p,3}, z_{p,4}) \in (0, 1)^4$, set the angles $\theta_{p,1} = \arccos(2z_{p,1} - 1)$, $\theta_{p,2} = 2\pi z_{p,2}$, and $\psi_p = 2\pi z_{p,3}$.
    The vector $\bp_p$ is defined via standard spherical coordinates $\theta_{p,1},\theta_{p,2}$, and $\psi_p$ is a polar angle coordinate that identifies $\be_p$ in the orthogonal plane to $\bp_p$ (see also \textup{\cite[Def.~2.1]{Galante2025}}), namely:
    \begin{equation*}
        \bp_p = \begin{pmatrix} \sin\theta_{p,1} \cos\theta_{p,2} \\ \sin\theta_{p,1} \sin\theta_{p,2} \\ \cos\theta_{p,1} \end{pmatrix}, 
        \qquad 
        \be_p = \begin{pmatrix} \cos\theta_{p,1} \cos\psi_p \cos\theta_{p,2} - \sin\psi_p \sin\theta_{p,2} \\ \cos\theta_{p,1} \cos\psi_p \sin\theta_{p,2} + \sin\psi_p \cos\theta_{p,2} \\ -\sin\theta_{p,1} \cos\psi_p \end{pmatrix}.
    \end{equation*}
    The evanescence strengths $(\eta_p,\zeta_p)$ are computed as in \eqref{eq:ev_strength_sampling} with $\xi_p = z_{p,4}$.
\end{itemize}
The underlying sampling of $(0, 1)^{n+1}$ can be carried out using various numerical paradigms, including random, quasi-random (e.g.\ Sobol sequences \cite{Bratley1988,Joe2003}), or deterministic approaches (e.g.\ exact equispaced directions $\bp_p\in\IS^1$ in 2D, or sets of approximately equispaced points $\bp_p\in\IS^2$ in 3D, as in \cite{Womersley2001,Hardin2016}), either with or without a tensor-product structure.
See \cite[\S8]{Parolin2023} (2D) and \cite[\S5.3]{Galante2025}, \cite[Def.~6.4]{GalanteLM} (3D), where Christoffel sampling was used in place of formula \eqref{eq:ev_strength_sampling}, for the description and the numerical comparison of different strategies, and \cite[\S3.5.4]{GalantePhD} for a comparison between Christoffel sampling and~\eqref{eq:ev_strength_sampling}.

\paragraph{2D EPW sampling: MATLAB implementation.}
The construction of the 2D approximation set in~\eqref{eq:EPW_space} fits in a few lines of code; a MATLAB implementation based on Sobol sampling is reported in Listing~\ref{lst:epw2d}.
Given the vertices of the polygon $K$, the wavenumber $\kappa$ and the
dimension $P$, the routine generates the Sobol points $\mathbf{z}_p\in(0,1)^3$, maps them to
the parameters $(\mathbf{p}_p,\mathbf{e}_p,\eta_p)$ via
\eqref{eq:ev_strength_sampling} and \eqref{eq:2D_dir}, and returns the matrix of the normalized
EPWs evaluated at a given set of points.

\begin{lstlisting}[style=Matlab-editor, basicstyle=\mlttfamily\footnotesize,
  frame=single,
  captionpos=b,
  caption={MATLAB evaluation of the normalized EPW basis of $T_P(K)$ in 2D.},
  label=lst:epw2d]
function Phi = epw_space_2d(X, V, kappa, P)
% Normalized EPW basis of T_P(K) on a polygon K with vertices V (M x 2),
% evaluated at the points X (N x 2): Phi is N x P.

    Z = net( sobolset(3), P ).';                                % z_p in (0,1)^3 (columns)

    theta = 2*pi*Z(1,:);                                        % directions
    psi   = 2*( Z(2,:) >= 1/2 ) - 1;
    p = [ cos(theta); sin(theta) ];
    e = psi .* [ -sin(theta); cos(theta) ];

    L    = P/4;                                                 % evanescence strengths
    zeta = max( 1, 2*L/( kappa*max(pdist(V)) ) * Z(3,:) );
    eta  = sqrt( zeta.^2 - 1 );

    m   = min( V*e, [], 1 );                                    % normalization
    Phi = exp( kappa*( 1i*zeta.*(X*p) - eta.*(X*e - m) ) );
end
\end{lstlisting}

\subsection{Approximation on a simplex: numerical examples}
\label{s:NumericsApprox}

To assess the approximation properties of the proposed Trefftz space $T_P(K)$, we perform numerical experiments on a simplex $K \subset \mathbb{R}^n$.
The approximation quality is evaluated by computing a projection of a target Helmholtz solution using the $H^1_\kappa(K)$-inner product, namely
\begin{equation} \label{eq:H1k}
(u, v)_{H^1_\kappa(K)} := (u, v)_{L^2(K)} + \kappa^{-2} (\nabla u, \nabla v)_{L^2(K)},\qquad u, v \in H^1(K),
\end{equation}
with associated norm $\|u\|^2_{H^1_\kappa(K)} := (u, u)_{H^1_\kappa(K)}$.

To obtain a stable projection in the presence of redundant basis functions, we rely on the frame approximation theory developed in \cite{Adcock2019,Adcock2020} and employ an oversampled formulation combined with truncated singular value decomposition (SVD) regularization.
Specifically, the trial space $T_P(K)$ in~\eqref{eq:EPW_space} is tested against a larger discrete space $T_{P\test}(K)$ of dimension $P\test > P$ also constructed as~\eqref{eq:EPW_space}.
It is possible, but not necessary, to choose the spaces such that $T_P(K)\subset T_{P\test}(K)$.
In our implementation, we adopt an oversampling factor of 10\%, setting $P\test = \lceil 1.1 P \rceil$.\footnote{The test space might be constructed with the Fourier truncation parameter $L$ in~\eqref{eq:Fourier_truncation} computed using either $P\test$ or $P$.
The latter choice implies that the same distribution is sampled in~\eqref{eq:ev_strength_sampling} to construct both trial and test spaces; in our numerical observations this gives slightly better results, in particular for spaces with large numbers of EPWs.}

For a Helmholtz solution $u\in H^1(K)$, the projection $\Pi_P u \in T_P(K)$ is defined as the least-squares solution of the overdetermined problem
\begin{equation} \label{eq:oversampled_projection}
    \text{find} \quad \Pi_P u \in T_P(K) \quad \text{such that} \quad (\Pi_P u, v)_{H^1_\kappa(K)} = (u, v)_{H^1_\kappa(K)} \quad \forall v \in T_{P\test}(K).
\end{equation}

Due to the inherent redundancy of plane-wave bases, the rectangular linear system $\mathbf{A} \mathbf{u} = \mathbf{b}$ arising from \eqref{eq:oversampled_projection}, with $\mathbf{A} \in \mathbb{C}^{P\test \times P}$ and $\mathbf{b} \in \mathbb{C}^{P\test}$, is severely ill-conditioned. To compute the regularized projection, we solve this system using a truncated SVD pseudo-inverse through the following steps:
\begin{itemize}
\item Compute the reduced SVD of $\mathbf{A}$, namely $\mathbf{A} = \mathbf{U} \boldsymbol{\Sigma} \mathbf{V}^*$, where 
$\mathbf U\in\IC^{P\test\times P}$ and $\mathbf V\in\IC^{P\times P}$ have orthonormal columns, and $\boldsymbol{\Sigma}=\operatorname{diag}(\varsigma_1,\dots,\varsigma_P)$ with singular values $\varsigma_1 \ge \varsigma_2 \ge \dots \ge \varsigma_P \ge 0$.

\item For a relative threshold $\epsilon > 0$ (hereafter set to $\epsilon = 10^{-14}$), 
let $\boldsymbol{\Sigma}_\epsilon^\dagger\in\IR^{P\times P}$ be diagonal with elements 
$(\boldsymbol{\Sigma}_\epsilon^\dagger)_{p,p}=1/\varsigma_p$ for $\varsigma_p \ge \epsilon \varsigma_1$ and $0$ otherwise.

\item Compute the regularized solution vector as 
$\mathbf{u}_\epsilon = \mathbf{V} (\boldsymbol{\Sigma}_\epsilon^\dagger( \mathbf{U}^* \mathbf{b}))$.

\end{itemize}
We chose a truncated SVD for its stability and robustness, despite its computa\-tional cost. 
Alternatives such as Tikhonov regularization or QR factorization are possible, see~\cite{BaBeDiTo2021,Barucq2024}.

In our experiments, the values of $\mathbf{z}_p$ introduced in \S~\ref{s:Sampling} are obtained using Sobol sampling (see Listing~\ref{lst:epw2d} for the 2D case).

For comparison purposes, we assess the performance of the EPW space in~\eqref{eq:EPW_space} against a PPW space of equal dimension $P$, spanned by the plane waves 
$\PW_{(\bp_p,\bullet,0)} (\bx)=\mathrm{e}^{\imath\kappa\bp_p\cdot\bx}$, i.e.\ with $\eta_p=0$ (and thus $\zeta_p=1$) for all $p=1,\dots,P$.
The same oversampling and regularization is used for PPWs as for EPWs.
The propagation directions $\bp_p\in\mathbb{S}^{n-1}$ coincide with those of the EPWs, i.e.\ they are obtained from the first $P$ points of the same Sobol sequence. The PPW sets are nested as $P$ increases, whereas the EPW ones are not, since all the $\eta_p$ are rescaled when $P$ changes, see \eqref{eq:ev_strength_sampling}.

\begin{figure}[pos=htbp]\centering
\begin{tikzpicture}[x=\textwidth, y=\textwidth]
  \node[anchor=south west, inner sep=0] at (0,0)
      {\includegraphics[width=\textwidth]{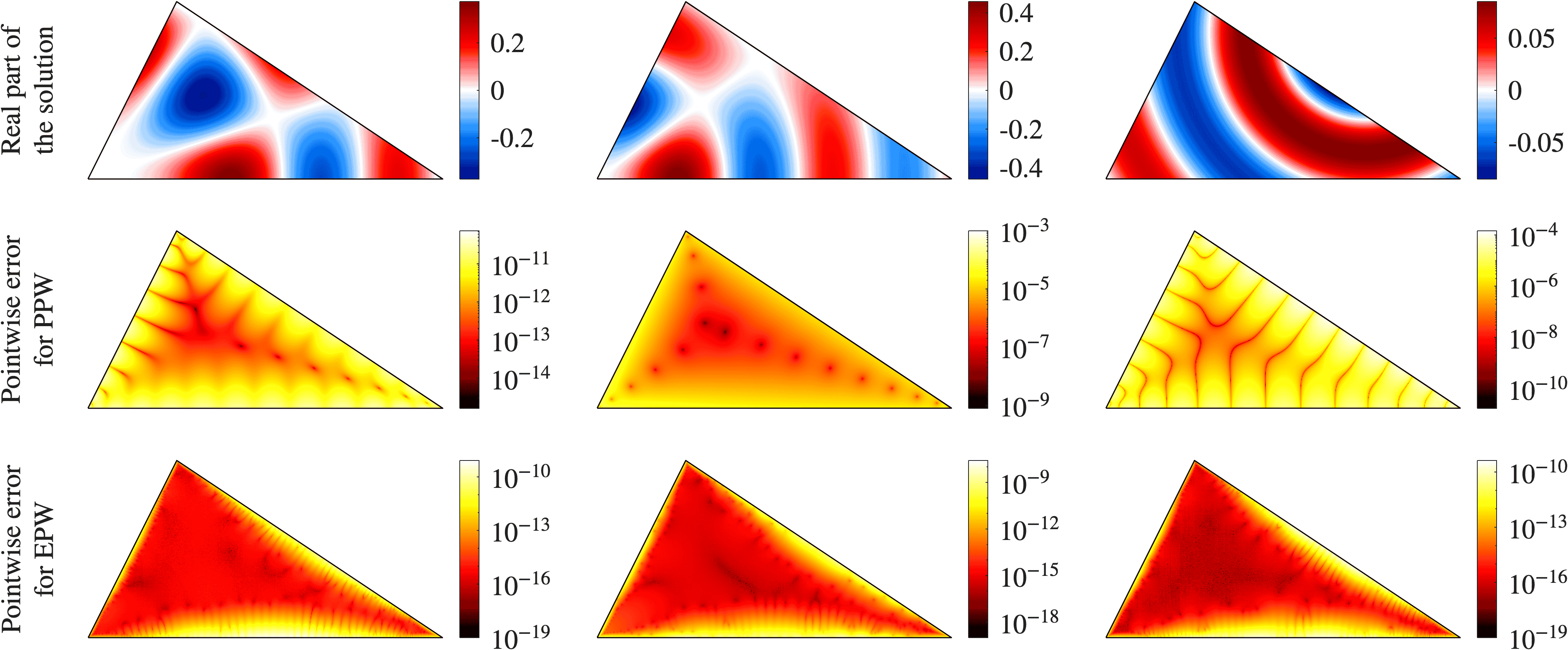}};
  \foreach \xc/\f in {0.165/{$\mathbf{x} \mapsto J_5(\kappa r)\,\mathrm{e}^{\imath 5 \theta}$},
                      0.5/{$\mathbf{x} \mapsto J_{5/2}(\kappa r)\,\mathrm{e}^{\imath \frac{5}{2} \theta}$},
                      0.84/{$\mathbf{x} \mapsto \frac{\imath}{4}H_0^{(1)}(\kappa |\bx - \mathbf{s}|)$}}
      \node[anchor=south,black] at (\xc, 0.412) {\f};
  \node[anchor=north west, inner sep=0] at (0,-0.025)
      {\includegraphics[width=1.0\textwidth,clip,trim=0 0 15 0]{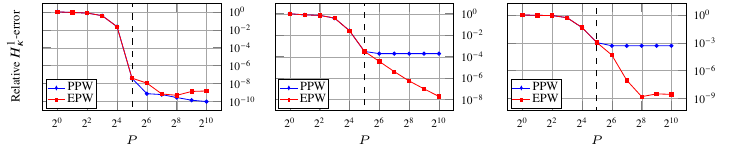}};
\end{tikzpicture}
    \caption{Approximation on a triangle $K$ ($\kappa=8$).
    First row: Real part of target solution fields.
    Second and third rows: Absolute error for PPW and EPW approximations with $P=2^{10}=1024$, respectively. 
    Fourth row: Relative $H^1_\kappa(K)$-error convergence comparison with respect to the space dimension $P$.
    The dashed lines denote $P=P\prop$: for $P\le P\prop$ all trial plane waves generated by the sampling recipe in \S~\ref{s:Recipe} are propagative.}
    \label{fig:4x3_2D}
\end{figure}

\subsubsection{Two dimensions: triangle}
To investigate the EPW approximation properties in two dimensions, we consider the triangle $K \subset \mathbb{R}^2$ with vertices $\mathcal{V}(K) = \{(0,0), (2,0), (1/2,1)\}$ and set the wavenumber to $\kappa = 8$.
We compare the EPW-based Trefftz space $T_P(K)$ against standard PPWs on three target solutions of the Helmholtz equation:
\begin{itemize}
    \item \emph{Smooth circular wave:} $u(\bx)=
    J_5(\kappa r) \mathrm{e}^{\imath 5 \theta}$, where $J_5$ is the Bessel function of order $5$ \cite[eq.~(10.2.2)]{DLMF} and $(r, \theta)$ are the polar coordinates of \(\bx\).
    
    \item \emph{Corner singularity:} $u(\bx)= J_{5/2}(\kappa r) \mathrm{e}^{\imath \frac{5}{2} \theta}$, fractional order gives bounded
    regularity, specifically $u \notin H^{7/2}(K)$.
    
    \item \emph{2D Fundamental solution:} $u(\bx)=\frac{\imath}{4} H_0^{(1)}(\kappa |\bx - \mathbf{s}|)$, where $\mathbf{s}$ is located at distance $\lambda/2 = \pi/\kappa$ from an edge; $H_0^{(1)}$ denotes the zero-order Hankel function \cite[eq.~(10.2.5)]{DLMF}.
\end{itemize}

The numerical results are summarized in Figure~\ref{fig:4x3_2D}.
The top row shows the real part of the target solutions, followed by the absolute approximation errors for PPWs (second row) and EPWs (third row) at a fixed DOF budget $P=2^{10}=1024$.
The bottom row reports the relative $H^1_\kappa(K)$ error convergence curves as a function of the dimension~$P$.

As consistently observed in \cite{Parolin2023,Galante2025}, PPWs accurately capture only propagative components.
Consequently, for the smooth circular wave (first column), which lacks evanescent features, the PPW and EPW spaces yield comparable approximation errors.
In contrast, for both the corner singularity and the fundamental solution (second and third columns), PPW error curves plateau once the space dimension $P$ exceeds the propagative threshold $P\prop=32$ defined in~\eqref{eq:Pprop}, as PPWs fail to capture the evanescent modes.
Conversely, EPWs enrich the approximation space with evanescent components, maintaining steady convergence and achieving significantly higher accuracy.

\begin{figure}[pos=htbp]
\centering
\begin{tikzpicture}[x=\textwidth, y=\textwidth]
  \node[anchor=south west, inner sep=0] at (0,0)
      {\includegraphics[width=\textwidth]{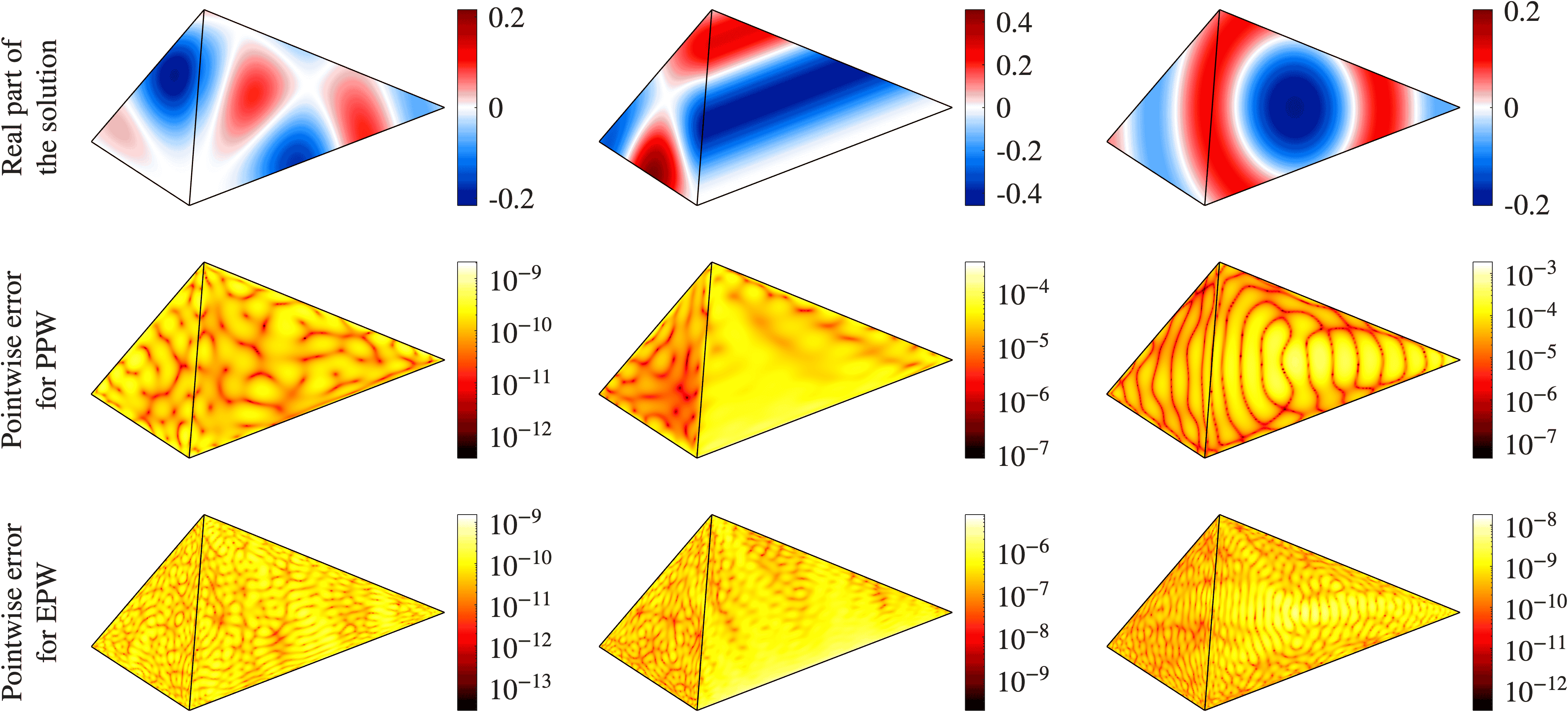}};
  \foreach \xc/\f in {0.2/{$\mathbf{x} \mapsto j_5(\kappa |\bx|)\, Y_5^3(\bx/|\bx|)$},
                      0.5/{$\mathbf{x} \mapsto J_{5/2}(\kappa \rho)\,\mathrm{e}^{\imath \frac{5}{2} \theta}$},
                      0.8/{$\mathbf{x} \mapsto \frac{\mathrm{e}^{\imath \kappa |\bx - \mathbf{s}|}}{4\pi |\bx - \mathbf{s}|}$}}
      \node[anchor=south,black] at (\xc, 0.4555+0.006) {\f};
  \node[anchor=north west, inner sep=0] at (0,-0.025)
      {\includegraphics[width=\textwidth,clip,trim=0 0 15 0]{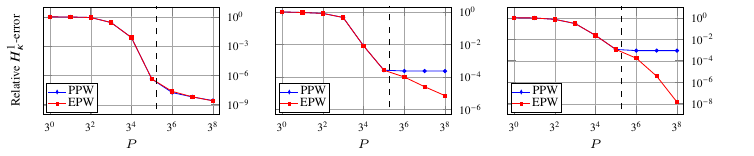}};
\end{tikzpicture}
    \caption{Approximation on a tetrahedron $K$ ($\kappa=8$). First row: Real part of target solution fields on the surface  $\partial K$. Second and third rows: Surface absolute error for PPW and EPW approximations with $P=3^8=6561$, respectively. Fourth row: relative $H^1_\kappa(K)$-error convergence comparison with respect to the space dimension $P$.
    The dashed line denotes $P=P\prop$.}
    \label{fig:4x3_3D}
\end{figure}

\subsubsection{Three dimensions: tetrahedron}
To investigate the approximation properties in three dimensions, we consider the tetrahedron $K \subset \mathbb{R}^3$ with vertices $\mathcal{V}(K) = \{(0,0,0),\, (2,0,0),\, (0,1,0),\, (1/2,1/2,1)\}$ and set the wavenumber to $\kappa = 8$.
We evaluate the performance of the EPW-based Trefftz space $T_P(K)$ against standard PPWs considering the following Helmholtz solutions:
\begin{itemize}
    \item \emph{Smooth spherical wave:} $u(\bx)= j_5(\kappa |\bx|) Y_5^3(\bx/|\bx|)$, where $j_5$ is the spherical Bessel function of order $5$ \cite[eq.~(10.47.3)]{DLMF} and $Y_5^3$ is the spherical harmonic of degree $5$ and order $3$ \cite[eq.~(14.30.1)]{DLMF}.

    \item \emph{Cylindrical singularity along an edge:} $u(\bx)= J_{5/2}(\kappa \rho) \mathrm{e}^{\imath \frac{5}{2} \theta}$, where $J_{5/2}$ is the Bessel function of fractional order $5/2$ and $(\rho,\theta,z)$ are cylindrical coordinates of \(\bx\), chosen in such a way that the
    $z$-axis contains an edge of $K$ and
    $\theta=0$ on one of the two adjacent faces.
The function is thus singular along the whole edge, and the fractional index limits the regularity, as $u \notin H^{7/2}(K)$.

    \item \emph{3D Fundamental solution:} $u(\bx)= \frac{\mathrm{e}^{\imath \kappa |\bx - \mathbf{s}|}}{4\pi |\bx - \mathbf{s}|}$, generated by a point source $\mathbf{s}$ located at distance $\lambda/2 = \pi/\kappa$ from a face of $K$.
\end{itemize}

Figure~\ref{fig:4x3_3D} displays the 3D numerical results, following the same layout as the 2D benchmarks.
The overall convergence behavior aligns closely with the 2D case: for the smooth spherical wave (first column), PPW and EPW spaces perform similarly, as the solution is well represented by purely propagative modes.
For the cylindrical singularity and the fundamental solution (second and third columns), PPWs stagnate as soon as $P$ exceeds the propagative threshold $P\prop=320$ defined in~\eqref{eq:Pprop}, owing to their inability to stably represent evanescent components.
In contrast, EPWs successfully resolve these localized modes, showing monotonic error decay as $P$ increases.

%=================================================================================================
\section{Trefftz discontinuous Galerkin method}\label{s:Galerkin}

\subsection{Boundary value problem}
\label{s:BVP}

Let $\Omega\subset\IR^n$ be a bounded Lipschitz domain.
Let $\bn$ denote the outward-pointing unit normal on $\partial\Omega$ and $\dn$ the normal derivative.
Let $\mu,\nu\in L^\infty(\Omega)$ be real, positive, piecewise-constant functions on a Lipschitz partition of $\Omega$, and $\sigma,Q\in L^\infty(\partial\Omega)$ with $\sigma>0$ and $|Q|\le1$.
We consider the following Helmholtz BVP
\begin{subequations}\label{eq:BVP}
\begin{align}
- \nabla\cdot(\mu\nabla u) - \kappa^2 \nu u&=0 &&\text{on }\Omega,\label{eq:BVP-PDE}\\
(\mu\dn u-\imath \kappa\sigma u) &= Q(-\mu\dn u-\imath\kappa\sigma u)+g  && \oon\partial\Omega,\label{eq:BVP-BC}
\end{align} 
\end{subequations}
for a sufficiently regular boundary datum $g$ and constant wavenumber $\kappa>0$.
In the part of $\deO$ where $Q=-1$, \eqref{eq:BVP-BC} is the Dirichlet condition $u=\frac{g}{-2\imath\kappa\sigma}$; where $Q=1$, \eqref{eq:BVP-BC} is the Neumann condition $\mu\dn u=\frac g2$.
We thus denote 
\begin{equation*}
\GD:=\{\bx\in\partial\Omega:\, Q(\bx)=-1\}, \quad 
\GN:=\{\bx\in\partial\Omega:\, Q(\bx)=1\}, \quad
\GR:=\{\bx\in\partial\Omega:\, |Q(\bx)|<1\},
\end{equation*}
where the subscript ``R'' stands for ``Robin''.

\begin{remark}[Boundary condition parameters]\label{rem:BC}
On $\GR$, condition \eqref{eq:BVP-BC} can be written as a classical Robin boundary condition $\mu\dn u-\imath\kappa\widetilde\sigma u=\widetilde g$ with $\widetilde\sigma=\sigma\frac{1-Q}{1+Q}$ and $\widetilde g=\frac g{1+Q}$.

The choice of $\sigma$ in the boundary condition is immaterial: for $u$ satisfying \eqref{eq:BVP-BC} and an arbitrary positive $\widehat\sigma$, we have 
$(\mu\dn u-\imath \kappa\widehat\sigma u) = \widehat Q(-\mu\dn u-\imath\kappa\widehat \sigma u)+\widehat g$
with coefficient $\widehat Q=\frac{\widehat\sigma(1+Q)-\sigma(1-Q)}{\widehat\sigma(1+Q)+\sigma(1-Q)}$ and data
$\widehat g=\frac{1+\widehat Q}{1+Q}g$ on $\GR\cup\GN$, and $\widehat g=\frac{\widehat \sigma}\sigma g$ on $\GD$.
\end{remark}

Denoting $H^1_{{\rm D},g}(\Omega):=\{v\in H^1(\Omega):\, v|_\GD=\frac{g}{-2\imath\kappa\sigma}\}$, the classical variational formulation of \eqref{eq:BVP} is:
\begin{equation}\label{eq:var}
\text{find } \ u\in H^1_{{\rm D},g}(\Omega) \ \text{ such that } \ \calA(u,v)=\calL(v)\quad\forall v\in H^1_{{\rm D},0}(\Omega), \ \text{ where}
\end{equation}
\begin{align*}
\calA(w,v)&:=\int_\Omega \big(\mu\nabla w\cdot\overline{\nabla v}-\kappa^2 \nu\, w\,\overline v\big)
-\int_{\GN\cup\GR}\imath\kappa\sigma\frac{1-Q}{1+Q}\, w\,\overline v,
\qquad
\calL(v):=\int_{\GN\cup\GR} \frac{g}{1+Q}\,\overline v.
\end{align*}
This is well-posed if $\GR$ has positive boundary measure, $\frac1{1+Q}\in L^\infty(\GR)$, and $g\in L^2(\partial\Omega)$ with $g|_{\GD}\in H^\frac12(\GD)$.
In the following we assume that these conditions are verified.

The sign convention in the impedance boundary condition \eqref{eq:BVP-BC} with $Q=0$ and $\sigma>0$ is consistent with the $\re^{-\imath\omega t}$ time dependence, in agreement with \cite{HMK02,BaBeDiTo2021,Barucq2024,LHM13}
and opposite to \cite{TrefftzSurvey,CED98,HiMoPe11,BUM08,GHP09,Lieu2016}, i.e.\ the time evolution of $u$ is $U(\bx,t)=\Re(u(\bx)\re^{-\imath\omega t})$.
In particular, with this convention, the plane wave $\re^{\imath\kappa\bd\cdot\bx}$ propagates in the direction $\Re(\bd)$.

\subsection{Trefftz-DG formulation}\label{s:TDG}
We briefly recall the Trefftz-DG scheme from e.g.\ \cite[\S~2]{HiMoPe11}, \cite[\S~2.2.1]{TrefftzSurvey} (see also \cite{GHP09}), where only the case $Q\in\{0,-1\}$ was considered.
See in particular \cite[\S~2.2.1]{TrefftzSurvey} for more details, references and relations with other methods.

Let $\calT$ be a mesh partitioning $\Omega$ in disjoint open Lipschitz elements ($\overline\Omega=\bigcup_{K\in\calT}\overline K$).
We denote by $\FI$ the mesh inner skeleton, i.e.\ the union of the internal element faces:
$\FI=(\bigcup_{K\in\calT}\partial K)\setminus\deO$.
For $K\in\calT$, denote by $\bn_K$ the outward-pointing unit normal on $\partial K$.
Averages $\mvl\bullet$ and normal jumps $\jmp{\bullet}$ of elementwise-defined functions $v$ and vector fields $\bw$ on an internal face $\partial K_1\cap\partial K_2$ between two elements $K_1$ and $K_2$ are defined as
\begin{align*}
\mvl{v}:=&\frac{v_{|K_1}+v_{|K_2}}2, &
\mvl{\bw}:=&\frac{\bw_{|K_1}+\bw_{|K_2}}2,
\\
\jmp{v}:=&v_{|K_1}\bn_{K_1}+v_{|K_2}\bn_{K_2}, &
\jmp{\bw}:=&\bw_{|K_1}\cdot\bn_{K_1}+\bw_{|K_2}\cdot\bn_{K_2}.
\end{align*}
We assume that the mesh $\calT$ is chosen such that $\mu$ and $\nu$ are constant on each element $K$.
We define the Trefftz space, i.e.\ the space of elementwise Helmholtz solutions, as 
\begin{equation}\label{eq:T(T)}
T(\calT):=\big\{v\in L^2(\Omega): \; v|_K\in H^1(K), \; \partial_{\bn_K}v\in L^2(\partial K)\text{ and }
-\mu\Delta v-\kappa^2\nu v=0 \text{ in }K \; \forall K\in \calT \big\}.
\end{equation}
To define the method, we first note that for every $u,v\in T(\calT)$ and every $K\in\calT$, integration by parts gives
\begin{equation}\label{eq:TrefftzIBP}
\int_{\partial K} (u\,\mu\overline{\dnK v}-\mu\dnK u\,\overline v)
=\int_K\nabla\cdot(u\,\mu\overline{\nabla v}-\mu\nabla u\,\overline v)
=0.
\end{equation}
Replacing $u,v$ in~\eqref{eq:TrefftzIBP} by discrete functions $u_h,v_h\in V_h$, with $V_h$ a subspace of $T(\calT)$, and the traces $u,\mu\dnK u$ on $\partial K$ by the ``numerical fluxes'' $\widehat{u_h}, \widehat{\mu\nabla u_h}$, we have
\begin{equation}\label{eq:DGelemental}
\int_{\partial K} \big(\widehat{u_h}\,\mu\overline{\dnK v_h}-\bn_K\cdot\widehat{\mu\nabla u_h}\,\overline v_h\big)
=0.
\end{equation}
Summing \eqref{eq:DGelemental} over the elements $K\in\calT$ gives
\begin{equation}\label{eq:ElementalSum}
\int_\FI (\widehat{u_h}\jmp{\mu\overline{\nabla v_h}}-\widehat{\mu\nabla u_h}\cdot\jmp{\overline v_h})
+\int_\deO(\widehat{u_h}\,\mu\odnvh-\bn\cdot\widehat{\mu\nabla u_h}\ovh)=0.
\end{equation}
We choose the numerical fluxes as 
\begin{align}\label{eq:FluxesQ}
\widehat{u_h}:=
&\begin{cases}
\mvl{u_h}+(\imath \kappa)^{-1}\beta\jmp{\mu\nabla u_h}  & \oon\FI,\\ \displaystyle
u_h+ \frac\delta{\imath\kappa\sigma(1-Q)}\big((1+Q)\mu\dn u_h-\imath\kappa\sigma(1-Q) u_h-g\big) &
\oon \GR,\\ \displaystyle
\frac g{-2\imath\kappa\sigma} &\oon \GD,\\\displaystyle
u_h+\frac{\beta}{\imath\kappa\sigma}\Big(\mu\dn u_h-\frac g2\Big) & \oon\GN,
\end{cases}\\
\widehat{\mu\nabla u_h}:=
&\begin{cases}
\mvl{\mu\nabla u_h}+\imath \kappa\alpha\jmp{u_h} &\oon\FI,\\ \displaystyle
\mu\nabla u_h - \frac{1-\delta}{1+Q}\big((1+Q)\mu\dn u_h-\imath\kappa\sigma(1-Q) u_h-g\big)\bn &
\oon\GR, \\ \displaystyle
\mu\nabla u_h + \alpha \Big(\imath\kappa\sigma u_h+\frac g2\Big)\bn & \oon \GD,\\ \displaystyle
\frac g2\bn &\oon \GN.
\end{cases}
\nonumber
\end{align}
for some parameter functions $\alpha$, $\beta$, $\delta$ such that
\begin{align*}
\alpha,\alpha^{-1}\in L^\infty(\FI\cup\GD),\qquad \beta,\beta^{-1}\in L^\infty(\FI\cup\GN), \qquad \delta,\delta^{-1}\in L^\infty(\GR).
\end{align*}
Such fluxes are consistent: with the solution $u$ of \eqref{eq:BVP} in place of $u_h$ in \eqref{eq:FluxesQ} they give $\widehat u=u$ and $\bn\cdot\widehat{\mu\nabla u}=\mu\dn u$ on all $\FI\cup\deO$.
Substituting the fluxes \eqref{eq:FluxesQ} in \eqref{eq:ElementalSum} we have the following
Trefftz-DG formulation: for a finite-dimensional Trefftz space $V_h\subset T(\calT)$,
\begin{align}\label{eq:TDG}
&\text{find } \ u\TDG\in V_h \ \text{ such that } \ 
\calA\TDG(u\TDG,v_h)=\calL\TDG(v_h) \quad \forall v_h\in V_h, \ \text{ where}
\\
&\calA\TDG(w_h,v_h):=
\int_\FI\Big(\mvl{w_h}\jmp{\mu\overline{\nabla v_h}}-\mvl{\mu\nabla w_h}\cdot\jmp{\ovh}
-\imath\kappa\alpha\jmp{w_h}\cdot\jmp{\ovh}
+(\imath\kappa)^{-1}\beta \jmp{\mu\nabla w_h}\jmp{\mu\overline{\nabla v_h}}\Big)
\nonumber\\
&\hspace{10mm}
+\int_{\GR}\Big(
\frac{\imath\kappa\sigma (1-Q)(\delta-1)}{1+Q} w_h\, \ovh
+(1-\delta)w_h\, \mu\odnvh
-\delta \mu\dn w_h\, \ovh
+\frac{(1+Q)\delta}{\imath\kappa\sigma(1-Q)} \mu\dn w_h\, \mu\odnvh\Big)
\nonumber\\
&\hspace{10mm}+\int_{\GD}\Big(-\mu\dnK w_h- \imath\kappa\sigma\alpha w_h\Big)\ovh
+\int_{\GN}\Big(\frac{\beta}{\imath\kappa\sigma}\mu\dn w_h  + w_h\Big)\mu\odnvh,
\nonumber\\
&\calL\TDG(v_h):=
\int_\GR\! g\Big(\frac\delta{\imath\kappa\sigma(1-Q)} \mu\odnvh +\frac{1-\delta}{1+Q}\ovh \Big)
+\int_\GD \frac g2 \Big(\frac1{\imath\kappa\sigma} \mu\odnvh + \alpha\ovh\Big)
+\int_\GN \frac g2 \Big(\frac{\beta}{\imath\kappa\sigma}\mu\odnvh+\ovh\Big).
\nonumber
\end{align}
For $Q=0$, $\GN=\emptyset$, $\mu=\nu=1$, and $\sigma=1$ on $\GD$, formulation \eqref{eq:TDG} coincides with \cite[eq.~(8)]{TrefftzSurvey}, taking into account that, due to the time-harmonic sign convention, the coefficients in the numerical fluxes, the bilinear form $\calA\TDG$ and the linear functional $\calL\TDG$ are the complex conjugate of those in \cite{HiMoPe11,TrefftzSurvey,GHP09}.

The fundamental result concerning the Trefftz-DG is that, if $\GR\ne\emptyset$, $\alpha,\beta$ are real and positive, $0<\delta<1$, and $Q$ is real, then the formulation \eqref{eq:TDG} is consistent, continuous, coercive and quasi-optimal \cite{HiMoPe11,TrefftzSurvey}:
\begin{align}\nonumber
\calA\TDG(u,v_h)&=\calL\TDG(v_h) &&\forall v_h\in V_h, \ u\text{ solution of \eqref{eq:BVP}},\\
|\calA\TDG(w,v)|&\le C_c\Tnorm{w}\TDGp\Tnorm{v}\TDG && \forall w,v\in T(\calT),\nonumber\\
-\Im\{\calA\TDG(v,v)\}&=\Tnorm{v}\TDG^2&& \forall v\in T(\calT), \nonumber\\
\Tnorm{u-u\TDG}\TDG&\le (1+C_c)\inf_{v_h\in V_h}\Tnorm{u-v_h}\TDGp && u,u\TDG\text{ solution of \eqref{eq:BVP}, \eqref{eq:TDG}}.
\label{eq:QO}
\end{align}
Here $C_c:=1+\|(\max\{\frac\delta{1-\delta},\frac{1-\delta}\delta\})^\frac12\|_{L^\infty(\GR)}$
and the Trefftz-DG norms are 
\begin{align*}
\Tnorm{v_h}\TDG^2
:=&\Big\|(\kappa\alpha)^\frac12\jmp{v_h}\Big\|_{L^2(\FI)}^2
+\Big\|\Big(\frac\beta\kappa\Big)^\frac12\jmp{\mu\nabla v_h}\Big\|_{L^2(\FI)}^2\\
&
+\Big\|\Big(\frac{\kappa\sigma (1-Q)(1-\delta)}{1+Q}\Big)^\frac12 v_h\Big\|_{L^2(\GR)}
+\Big\|\Big(\frac{(1+Q)\delta}{\kappa\sigma(1-Q)}\Big)^\frac12 \mu\dn v_h\Big\|_{L^2(\GR)}
\\
&+\Big\|(\kappa\sigma\alpha)^\frac12 v_h\Big\|_{L^2(\GD)}^2
+\Big\|\Big(\frac\beta{\kappa\sigma}\Big)^\frac12 \mu\dn v_h\Big\|_{L^2(\GN)}^2,
\\
\Tnorm{v}\TDGp^2:=&\Tnorm{v}\TDG^2
+\Big\|\Big(\frac\kappa\beta\Big)^{\frac12}\mvl{v}\Big\|_{L^2(\FI)}^2
+\Big\|\Big(\frac1{\kappa\alpha}\Big)^{\frac12}\mvl{\mu\nabla_h v}\Big\|_{L^2(\FI)}^2\\
& + \Big\|\Big(\frac1{\kappa\sigma\alpha}\Big)^{\frac12}\mu\dn v\Big\|_{L^2(\GD)}^2
+\Big\|\Big(\frac{\kappa\sigma}\beta\Big)^{\frac12} v\Big\|_{L^2(\GN)}^2.
\end{align*}
These seminorms are indeed norms on $T(\calT)$ because $\Tnorm{u}\TDG=0$ for $u\in T(\calT)$ implies that $u$ is solution of problem \eqref{eq:BVP} with $g=0$, which is uniquely solvable for $u=0$ under the assumptions stipulated (in particular, $\GR$ has positive boundary measure).
To prove \eqref{eq:QO}: 
consistency is a consequence of the consistency of the fluxes \eqref{eq:FluxesQ};
continuity follows from repeated applications of the Cauchy--Schwarz inequality;
coercivity $-\Im\{\calA\TDG(v,v)\}=\Tnorm{v}\TDG^2$ is proved integrating by parts elementwise as in \cite[Prop.~3.3]{HiMoPe11}.
Moreover, the linear functional is continuous: for $v\in T(\calT)$
\begin{equation*}
|\calL\TDG(v)|\le \bigg(
\Big\|\Big(\frac1{\kappa\sigma(1-Q^2)}\Big)^\frac12 g\Big\|_{L^2(\GR)}
+\frac12\Big\|\Big(\frac{\alpha}{\kappa\sigma}\Big)^\frac12 g\Big\|_{L^2(\GD)}
+\frac12\Big\|\Big(\frac{\beta}{\kappa\sigma}\Big)^\frac12 g\Big\|_{L^2(\GN)}
\bigg) \Tnorm{v}\TDGp.
\end{equation*}

The quasi-optimality bound \eqref{eq:QO} controls the Galerkin error in the skeleton norm $\Tnorm{\cdot}\TDG$ only: estimates on the mesh-independent $L^2(\Omega)$ norm have been proved using a duality argument, see \cite[Thm.~3.1]{MOW99} and \cite[Cor.~1]{TrefftzSurvey}.

\subsection{Ultra-weak variational formulation (UWVF)}
\label{s:UWVF}
For a real positive $\tau\in L^\infty(\deO\cup\FI)$, define two impedance traces on each element $K\in\calT$:
\begin{equation*}
\gamma_\pm^K: \big\{w\in H^1(K):\, \Delta w\in L^2(K),\,\dnK w\in L^2(\partial K)\big\}\to L^2(\partial K),\qquad
\gamma_\pm^K w:= \pm \mu\dnK w -\imath \kappa\tau w.
\end{equation*}
Integration by parts and the Trefftz property \eqref{eq:T(T)} give the isometry property
\begin{align*}
\int_\deK \gamma_-^K w\, \overline{\gamma_-^K v}
&=\int_\deK \Big(\mu\dnK w\, \mu\overline{\dnK v}+\kappa^2\tau^2 w\,\overline v 
+\imath\kappa\tau(- \mu\dnK w\, \overline v + w\, \mu\overline{\dnK v})\Big)
\\
&\!\!\!\overset{\eqref{eq:TrefftzIBP}}=\int_\deK \Big(\mu\dnK w\, \mu\overline{\dnK v}+\kappa^2\tau^2 w\,\overline v 
+\imath\kappa\tau( \mu\dnK w\, \overline v - w\, \mu\overline{\dnK v})\Big)
=\int_\deK \gamma_+^K w\, \overline{\gamma_+^K v}
\end{align*}
for all $w,v\in T(\calT)$ and all $K\in \calT$.
In particular, $\|\gamma_-^K w\|_{L^2(\deK)}=\|\gamma_+^K w\|_{L^2(\deK)}$
\cite[Lem\-ma~1.12]{CED98}.

Assume that $\tau=\sigma$ on $\GR\cup\GD$.
For a given finite-dimensional $V_h\subset T(\calT)$, the UWVF of the BVP \eqref{eq:BVP} is the following variational problem:
\begin{align}\label{eq:UWVF}
 &\text{find } \ u\UW\in V_h \ \text{ such that } \ 
\calA\UW(u\UW,v_h)=\calL\UW(v_h) \quad \forall v_h\in V_h, \ \text{ where}
\end{align}
\begin{align*}
&\calA\UW(w,v):=
\sum_{K\in\calT} \int_\deK \frac1{2\imath \kappa\tau}\gamma_-^K w\,\overline{\gamma_-^K v}
-\sum_{K_1\in\calT}\sum_{K_2\in\calT} \int_{\deK_1\cap\deK_2}\!
\frac1{2\imath \kappa\tau}\gamma_-^{K_1} w\, \overline{\gamma_+^{K_2} v}
-\sum_{K\in\calT}\int_{\deK\cap\deO}  \frac Q{2\imath \kappa\tau}\gamma_-^K w\,\overline{\gamma_+^K v},\\
&\calL\UW(v):=
\sum_{K\in\calT}\int_{\deK\cap\deO} \frac1{2\imath \kappa\tau} g\,\overline{\gamma_+^K v}.
\end{align*}
Up to a scalar factor, this corresponds to \cite[eq.~(1.4)]{CED98} (with the opposite time-harmonic sign convention and $|Q|<1$), \cite[eq.~(15)]{HMK02} (where we correct a sign error in the term containing $Q$), and \cite[eq.~(2.15)]{BUM08} (with $Q=0$).

\subsection{Relation between the Trefftz-DG and the UWVF}
\label{s:TDGvsUWVF}
Expanding the $\gamma_\pm^K$ traces in the definition of $\calA\UW(\cdot,\cdot)$ we have:
\begin{align*}
\calA\UW(w,v)
=&\int_\FI \Big( \frac1{2\imath \kappa\tau}\jmp{\mu\nabla w} \jmp{\mu\overline{\nabla v}}
-\frac{\imath\kappa\tau}2 \jmp w\cdot\jmp{\overline v}
+\mvl{w}\jmp{\mu\overline{\nabla v}}
-\mvl{\mu\nabla w}\cdot \jmp{\overline v}\Big)
\\
&+\frac12\int_\deO \Big(\frac1{\imath \kappa\tau}\mu\dn w+w\Big)
\big(\overline{(1+Q)\mu\dn v + \imath \kappa\tau(1-Q) v} \big).
\end{align*}
The two formulations \eqref{eq:TDG} and \eqref{eq:UWVF} coincide, meaning that
\begin{align*}
\calA\UW(w,v)=\calA\TDG(w,v), \qquad
\calL\UW(v)=\calL\TDG(v) \qquad \forall w,v\in T(\calT),
\end{align*}
if, and only if, the Trefftz-DG and UWVF parameters are chosen such that
\begin{align}\label{eq:ParamTDGUWVF}
&\alpha\beta=\frac14 \; \oon \FI, \quad \;
\alpha=1 \; \oon \GD, \quad\;
\delta=\frac{1-Q}2 \; \oon\GR, \quad\;
\tau=\begin{cases}
2\alpha=\frac1{2\beta}=\sqrt\frac\alpha\beta &\oon \FI,\\
\sigma& \oon \GR,\\
\sigma & \oon \GD,\\
\frac\sigma\beta& \oon \GN.
\end{cases}
\end{align}
In particular, for any $\tau\in L^\infty(\deO\cup\FI)$ with $\mathrm{ess}\inf_{\deO\cup\FI}\tau>0$, the UWVF \eqref{eq:UWVF} can be recast as a Trefftz-DG \eqref{eq:TDG} for a suitable choice of $\alpha,\beta,\delta$, possibly adapting $\sigma,Q$ as in Remark~\ref{rem:BC}.
Thus, with $\GR\ne\emptyset$, the UWVF \eqref{eq:UWVF} is well-posed, coercive and quasi-optimal as in \eqref{eq:QO}.

The relation between the UWVF and the DG method was already recognised in \cite{BUM08,GHP09,Barucq2024,Gabard2007,GGH11} under different assumptions, either considering DG schemes for elliptic equations (as in our case) or for first-order hyperbolic systems.

\subsection{UWVF linear system}
\label{s:UWVFlse}
Let $N:=\dim V_h$ and $\{\varphi_1,\ldots,\varphi_N\}$ be a basis of the discrete Trefftz space $V_h$.
Assume that each basis element $\varphi_\ell$ is supported on a single mesh element.
Recalling \eqref{eq:UWVF}, as in \cite[eq.~(2.22)--(2.23)]{CED98} and \cite[eq.~(23)--(24)]{HMK02}, define the matrices $\mD,\mC\in \IC^{N\times N}$ with entries
\begin{align}\label{eq:DC}
D_{\ell,m}:=&
\sum_{K\in\calT} \int_\deK \frac1{2\imath \kappa\tau}\gamma_-^K \varphi_m\,\overline{\gamma_-^K \varphi_\ell},
\hspace{50mm} 1\le\ell,m\le N,
\\
C_{\ell,m}:=&
\sum_{K_1\in\calT}\sum_{K_2\in\calT} \int_{\deK_1\cap\deK_2}
 \frac1{2\imath \kappa\tau}\gamma_-^{K_1} \varphi_m\, \overline{\gamma_+^{K_2} \varphi_\ell}
+\sum_{K\in\calT}\int_{\deK\cap\deO}  \frac Q{2\imath \kappa\tau}\gamma_-^K \varphi_m\,\overline{\gamma_+^K \varphi_\ell},
\nonumber
\end{align}
and the vector $\bb\in\IC^N$ with components $b_\ell:=\calL\UW(\varphi_\ell)$.

Then $(\mD-\mC)\bu=\bb$ is the Galerkin linear system of the UWVF \eqref{eq:UWVF} and, by the relation with the Trefftz-DG and \eqref{eq:QO}, $\mD-\mC$ is invertible and  $-\Im\{\bv^*(\mD-\mC)\bv\}\ge C|\bv|^2$ for all $\bv\in\IC^N$ and some $C>0$.

The impedance mass matrix $\mD$ in \eqref{eq:DC} is Hermitian, positive definite, and block-diagonal with each block corresponding to a mesh element.
Adapting \cite[Lemma~2.5]{CED98} to the present setting, we see that the eigenvalues of $\mD^{-1}\mC$ are contained in the unit disc $\{\lambda\in\IC:\,|\lambda|\le1\}$ and 1 is not an eigenvalue.
Thus the eigenvalues of $\mI-\mD^{-1}\mC$ lie in $\{\lambda\in\IC:\, |\lambda-1|\le1,\, \Re(\lambda)>0\}$.
As in \cite[eq.~(26)]{HMK02}, the UWVF \eqref{eq:UWVF} leads to the linear system 
\begin{equation}\label{eq:LSE}
(\mI-\mD^{-1}\mC)\bu=\mD^{-1}\bb.
\end{equation}

The favourable spectral properties of the linear system \eqref{eq:LSE} ensured by \cite[Lemma~2.5]{CED98} are no longer guaranteed if it is derived from a Trefftz-DG formulation \eqref{eq:TDG} whose flux parameters $\alpha,\beta,\delta$ do not satisfy conditions \eqref{eq:ParamTDGUWVF} and that cannot be recast in the UWVF form.

\begin{remark}[No need for quadrature]\label{rem:quadrature}
    If the mesh elements are polygons (polyhedra), all faces are straight edges (flat faces), 
    the parameter functions $\alpha,\beta,\delta,\sigma,Q,\tau$ are constant on each mesh face,
    and EPW basis functions are used, then all entries in
    the Galerkin matrix of the Trefftz-DG system \eqref{eq:TDG} and the
    matrices $\mD$ and $\mC$ in~\eqref{eq:LSE} can be computed analytically,
    since they reduce to integrals of complex exponentials; see
    e.g.~\cite[\S~4.1]{TrefftzSurvey}.
    Special care has to be taken in the case where \(|\kappa (\mathbf{d}_{p} - \overline{\mathbf{d}_{p'}})|\) is small,
    where \(\mathbf{d}_{p}\) and \(\mathbf{d}_{p'}\) are the direction vectors of the trial and test basis functions.
    Dispensing with quadrature rules allows extremely fast and accurate matrix assemblies.
\end{remark}

\subsection{Oversampling and elementwise SVD regularization}
\label{s:SVD}

The implementation of the linear system \eqref{eq:LSE} requires the inversion of the block-diagonal matrix $\mD$ \eqref{eq:DC}.
This can be done cheaply and in parallel, as every block corresponds to a single matrix element.
However, for a plane-wave based discrete space $V_h$ (either involving only PPWs or also EPWs), the blocks of $\mD$ are typically very ill-conditioned, so $\mD^{-1}$ introduces strong numerical instabilities.
To prevent this from happening, in agreement with the general strategy of \cite{Adcock2019,Adcock2020}, we regularize the system \eqref{eq:LSE} using \emph{(i)} oversampling and \emph{(ii)} elementwise SVD truncation as we now explain.
Let
\begin{equation*}
V\trial=\prod_{K\in\calT}V\trial_K \quad\text{and}\quad V\test=\prod_{K\in\calT}V\test_K
\end{equation*}
be two finite-dimensional subspaces of $T(\calT)$ in \eqref{eq:T(T)} with $V\trial_K$ and $V\test_K$ supported in $K\in\calT$.
We set
\begin{equation}\label{eq:NtestNtrial}
N\test:=\dim(V\test)\ge N\trial:=\dim(V\trial), \qquad
N\test_K:=\dim(V\test_K)\ge N\trial_K:=\dim(V\trial_K).  
\end{equation}
Let
$\{\varphi_{K,\ell}^\bullet\}_{\ell=1,\ldots,N^\bullet_K}$ be a basis of
$V^\bullet_K$, for $\bullet\in\{$trial,test$\}$.
We introduce the tall matrix
$\mD_K\in \IC^{N\test_K\times N\trial_K}$
with entries $[\mD_K]_{\ell,m}=
\int_\deK \frac1{2\imath \kappa\tau}\gamma_-^K \varphi_{K,m}\trial\,\overline{\gamma_-^K \varphi_{K,\ell}\test},$
for $1\le\ell\le N_K\test$ and $1\le m\le N_K\trial$ (compare with \eqref{eq:DC}).
Let $\mD_K=\mU_K\mSigma_K\mV_K^*$ be the SVD of $\mD_K$ and $\varsigma_1\ge\varsigma_2\ge\cdots\ge\varsigma_{N_K\trial}\ge0$ be the corresponding singular values.
Let $0<\epsilon<1$ be a small regularization parameter, larger than the machine precision
(in the numerical experiments in \S~\ref{s:Numerics} we take $\epsilon=10^{-14}$).
Let the local numerical $\epsilon$-rank $R_K$ be the number of singular values with $\varsigma_\ell\ge\epsilon\varsigma_1$, let $\mU_{K,\epsilon}$ and $\mV_{K,\epsilon}$ collect the first $R_K$ columns of $\mU_K$ and $\mV_K$, respectively, and let $\mSigma_{K,\epsilon}:=\mathrm{diag}(\varsigma_1,\ldots,\varsigma_{R_K})$.
Denote by $\mU_\epsilon$, $\mSigma_\epsilon$ and $\mV_\epsilon$ the block-diagonal matrices with blocks $\mU_{K,\epsilon}$, $\mSigma_{K,\epsilon}$ and $\mV_{K,\epsilon}$, respectively, and set 
$\mD_\epsilon^\dagger:=\mV_\epsilon\mSigma_\epsilon^{-1}\mU_\epsilon^*$.
Then, denoting $\mC\in \IC^{N\test\times N\trial}$ analogously to \eqref{eq:DC}, the linear system \eqref{eq:LSE} is approximated by the square $N\trial\times N\trial$ system
\begin{equation}\label{eq:LSEreg}
(\mI-\mD_\epsilon^\dagger\mC)\bu=\mD_\epsilon^\dagger\bb.
\end{equation}
This elementwise SVD truncation strategy, without the oversampling (i.e.\ with $V_K\test=V_K\trial$), was proposed in \cite[\S~3.2--3.3]{BaBeDiTo2021}, along with Tikhonov regularization (i.e.\ $\mSigma_K$ is replaced by $\mathrm{diag}(\max\{\varsigma_\ell,\epsilon\varsigma_1\})_{\ell=1,\ldots,N_K\trial}$) and elementwise QR factorization.
A single-element Trefftz approximation with oversampling and regularization by QR decomposition was described in \cite{HuybrechsOlteanu2019}.

The regularized linear system \eqref{eq:LSEreg} is sparse and can be solved with any direct or iterative method.
It is possible to reduce the dimension of the linear sytem as described in the next section.

\subsection{Reduced linear system and linear solver}
\label{s:reducedsys}

We set $R:=\sum_{K\in\calT}R_K\le N\trial$, and
we consider the square $R\times R$ system
\begin{equation}\label{eq:LSEred}
(\mI-\mSigma_\epsilon^{-1}\mU_\epsilon^*\mC\mV_\epsilon)\bv=\mSigma_\epsilon^{-1}\mU_\epsilon^*\bb.
\end{equation}
Since the columns of $\mV_{K,\epsilon}$ are columns of the unitary matrix $\mV_K$, we have $\mV_\epsilon^*\mV_\epsilon=\mI\in\IR^{R\times R}$, thus $|\mV_\epsilon\mathbf{y}|=|\mathbf{y}|$ for all $\mathbf{y}\in\IC^R$.
Moreover, $\mD_\epsilon^\dagger\bb=\mV_\epsilon\mSigma_\epsilon^{-1}\mU_\epsilon^*\bb$ and $(\mI-\mD_\epsilon^\dagger\mC)\mV_\epsilon=\mV_\epsilon(\mI-\mSigma_\epsilon^{-1}\mU_\epsilon^*\mC\mV_\epsilon)$.
These relations imply the following properties:
\begin{itemize}
\item $\bu\in\IC^{N\trial}$ solves \eqref{eq:LSEreg} if and only if $\bu=\mV_\epsilon\bv$ with $\bv\in\IC^R$ solving \eqref{eq:LSEred}.
Indeed, if $\bv$ solves \eqref{eq:LSEred}, then $\mV_\epsilon\bv$ solves \eqref{eq:LSEreg}; conversely, a solution of \eqref{eq:LSEreg} satisfies $\bu=\mV_\epsilon\mSigma_\epsilon^{-1}\mU_\epsilon^*(\bb+\mC\bu)$, so it lies in the range of $\mV_\epsilon$ and $\bu=\mV_\epsilon\bv$ with $\bv:=\mV_\epsilon^*\bu$.
Substituting this in the previous identity and multiplying on the left by $\mV_\epsilon^*$, since $\mV_\epsilon^*\mV_\epsilon=\mI$, we obtain that $\bv$ solves \eqref{eq:LSEred}.
\item The matrix of \eqref{eq:LSEreg} is invertible if and only if the matrix of \eqref{eq:LSEred} is, and $\mD_\epsilon^\dagger\mC$ and $\mSigma_\epsilon^{-1}\mU_\epsilon^*\mC\mV_\epsilon$ have the same nonzero eigenvalues.
Indeed, let $\mV_\perp$ be the block-diagonal matrix whose blocks contain the last $N\trial_K-R_K$ columns of $\mV_K$, so that $(\mV_\epsilon,\mV_\perp)$ is unitary and $\mV_\perp^*\mD_\epsilon^\dagger=\mathbf{0}$. Then,
\begin{equation*}
(\mV_\epsilon,\mV_\perp)^*\mD_\epsilon^\dagger\mC(\mV_\epsilon,\mV_\perp)
=\begin{pmatrix}\mSigma_\epsilon^{-1}\mU_\epsilon^*\mC\mV_\epsilon & \mSigma_\epsilon^{-1}\mU_\epsilon^*\mC\mV_\perp\\ \mathbf{0} & \mathbf{0}\end{pmatrix}.
\end{equation*}
\item GMRES with zero initial guess behaves in the same way on \eqref{eq:LSEreg} and on \eqref{eq:LSEred}.
More precisely, the relations above give
$(\mI-\mD_\epsilon^\dagger\mC)^j\mD_\epsilon^\dagger\bb=\mV_\epsilon(\mI-\mSigma_\epsilon^{-1}\mU_\epsilon^*\mC\mV_\epsilon)^j\mSigma_\epsilon^{-1}\mU_\epsilon^*\bb$ for all $j\ge0$, so the Krylov spaces of \eqref{eq:LSEreg} are the images through $\mV_\epsilon$ of those of \eqref{eq:LSEred}.
Hence, every element of the Krylov spaces of \eqref{eq:LSEreg} is of the form $\mathbf{x}=\mV_\epsilon\mathbf{y}$, with $\mathbf{y}$ in the corresponding Krylov space of \eqref{eq:LSEred}, and for such $\mathbf{x}$
\begin{equation*}
\mD_\epsilon^\dagger\bb-(\mI-\mD_\epsilon^\dagger\mC)\mathbf{x}
=\mV_\epsilon\big(\mSigma_\epsilon^{-1}\mU_\epsilon^*\bb-(\mI-\mSigma_\epsilon^{-1}\mU_\epsilon^*\mC\mV_\epsilon)\mathbf{y}\big),
\end{equation*}
i.e.\ the residual of \eqref{eq:LSEreg} at $\mathbf{x}$ is $\mV_\epsilon$ times the residual of \eqref{eq:LSEred} at $\mathbf{y}$, and the two residuals have the same Euclidean norm since $\mV_\epsilon^*\mV_\epsilon=\mI$.
Therefore, the minimal residual norms over the Krylov spaces of the two systems coincide at every iteration, and, in exact arithmetic, GMRES stops after the same number of iterations.
\end{itemize}

To prevent instabilities, in the computation of the right-hand side $\mSigma_\epsilon^{-1}\mU_\epsilon^*\bb$ of \eqref{eq:LSEred} and 
$\mSigma_\epsilon^{-1}\mU_\epsilon^*\mC\mV_\epsilon$, the multiplication with the factors of the SVD should
be computed from right to left as $\mSigma_\epsilon^{-1}(\mU_\epsilon^*\bb)$
and $\mSigma_\epsilon^{-1}(\mU_\epsilon^*(\mC\mV_\epsilon))$.

The reduction from~\eqref{eq:LSEreg} to~\eqref{eq:LSEred} affects neither the number of GMRES iterations nor the assembly, but it reduces the memory requirement and the cost of each iteration.
The memory requirement to store the matrices $\mV_\epsilon\mSigma_\epsilon^{-1}\mU_\epsilon^*\mC$ and $\mSigma_\epsilon^{-1}\mU_\epsilon^*\mC\mV_\epsilon$
is proportional to the sizes of the blocks associated with neighboring elements $K,K'$, namely to $N\trial_K\times N\trial_{K'}$ and $R_K\times R_{K'}$ respectively, so the total memory 
saving scales with $(R_K/N_K\trial)^2$.

%==========================================================================================================

\section{Numerical experiments}\label{s:Numerics}

In all the following numerical experiments, the material parameters in \eqref{eq:BVP-PDE} are $\mu=\nu=1$, and the boundary condition parameters in \eqref{eq:BVP-BC} are $Q=0$ and $\sigma=1$.
The numerical-flux parameters \eqref{eq:FluxesQ} are taken as $\alpha=\beta=\delta=\frac12$, except for $\alpha=1$ on $\GD$ when this is present, so that the Trefftz-DG scheme is equivalent to the UWVF; recall~\eqref{eq:ParamTDGUWVF}.
All meshes are polytopal (triangles in 2D) and quasi-uniform.
The local discrete spaces $V_K\trial$ and $V_K\test$ are constructed as in
\S~\ref{s:Recipe} with the same $P=N_{K}\trial$ and $P=N_{K}\test$, respectively, for each
element of a mesh $\calT$, so that $N\trial=|\calT|N_K\trial$ and $N\test=|\calT|N_K\test$ in \eqref{eq:NtestNtrial}.
The regularization parameter is $\epsilon=10^{-14}$ and the oversampling ratio is 10\% (i.e.\ $N_K\test = \lceil 1.1 N_K\trial \rceil$ for each $K$).
To solve the linear systems, we use GMRES without restart as an iterative solver.
The 2D experiments in \S~\ref{s:Num2D} are implemented in \texttt{Julia}, the 3D ones in \S~\ref{s:Num3D} in MATLAB.

\subsection{Trefftz-DG method in 2D}
\label{s:Num2D}

\subsubsection{Convergence to smooth, near-singular and singular solutions}
\label{s:Num2DDOFs}
\begin{figure}[pos=phtb]
    \centering
    \includegraphics[height=0.2\textheight]{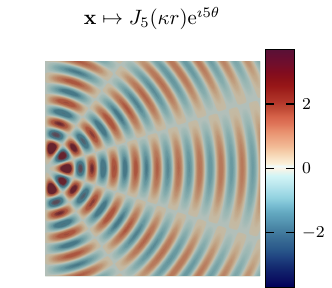}
    \hspace{-20pt}
    \includegraphics[height=0.2\textheight]{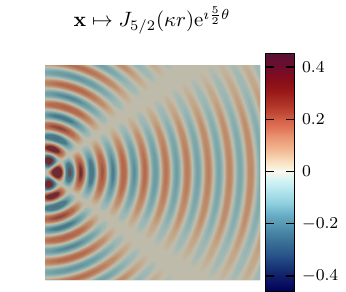}
    \hspace{-20pt}
    \includegraphics[height=0.2\textheight]{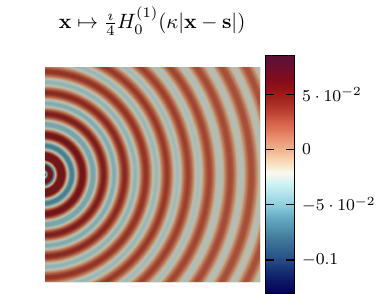}
    \caption{Real part of the three target solutions on $\Omega$ for $\kappa=64$.}
    \label{fig:2dplots}
\end{figure}

The Trefftz-DG method described in \S~\ref{s:Galerkin} is first applied in 2D to the approximation of the three target functions
introduced in \S~\ref{s:NumericsApprox} at different wavenumbers.
We use as source term a non-homogeneous Robin boundary condition, i.e.\ $\GD=\GN=\emptyset$ in \eqref{eq:BVP}.
The domain is the square $\Omega=(0,1)\times(-\frac12,\frac12)$ and is partitioned in a mesh of $42$ triangles.
For $\kappa \in  \{8, 64, 512\}$ we have $\frac{h}{\lambda} \in \{\frac{1}{\pi},
\frac{8}{\pi}, \frac{64}{\pi}\}$, where $h=\frac{1}{4}$ is the length of the mesh edges
on the boundary of the square and $\lambda=\frac{2\pi}{\kappa}$ is the wavelength.
The singularity $\mathbf{s}$ of the fundamental solution is placed outside the
square at a distance of a tenth of a wavelength away from the origin.
See Figure~\ref{fig:2dplots} for a representation of the three solutions on $\Omega$ for the intermediate wavenumber \(\kappa=64\).

\begin{figure}[pos=phtb]
    \centering
    \includegraphics[width=\textwidth]{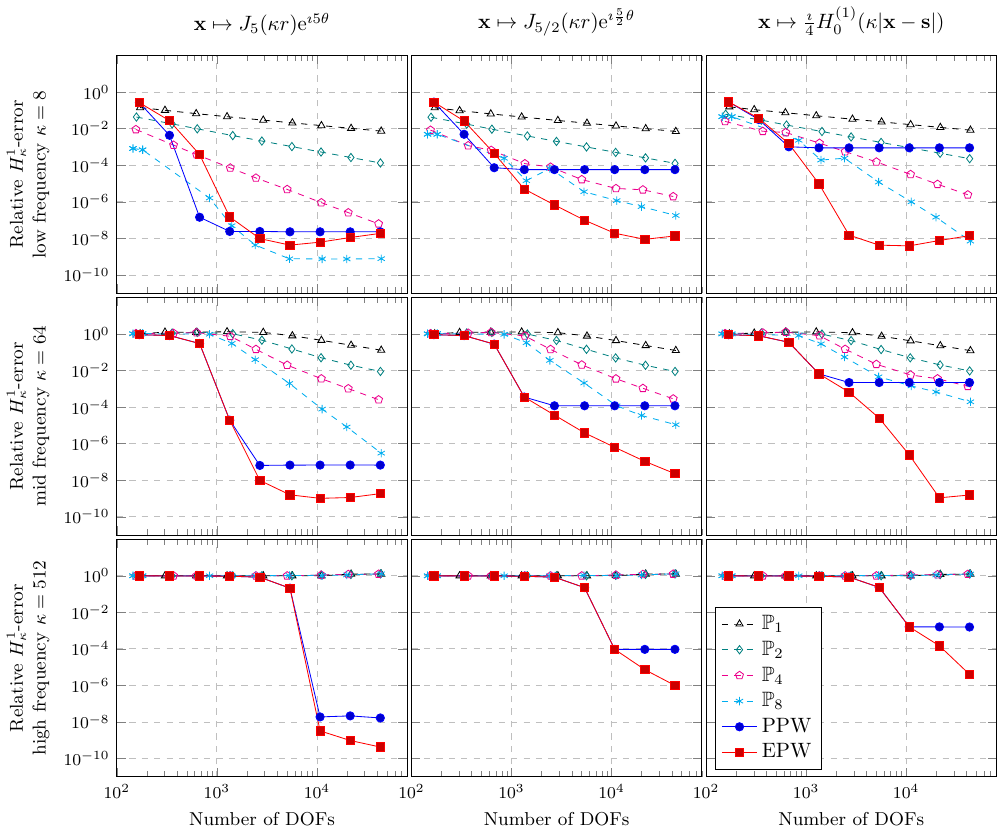}
    \caption{
        Numerical tests for the examples in \S~\ref{s:Num2DDOFs}.
        Continuous lines: PPW and EPW Trefftz-DG approximation on an unstructured mesh of the unit square with $42$ cells. Dashed lines: $\mathbb{P}_{p}$-FEM approximation obtained from $h$-refinement for fixed polynomial degree $p$.
        Wavenumber $\kappa \in \{8, 64, 512\}$ from top to bottom.
    }
    \label{fig:vsP}
\end{figure}

\begin{figure}[pos=phtb]
    \centering
    \rotatebox{90}{\qquad $|u-u\TDG|$, PPWs}
    \includegraphics[width=.34\textwidth]{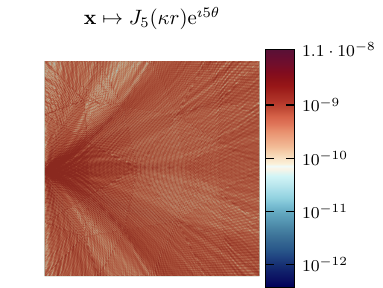}
    \hspace{-20pt}
    \includegraphics[width=.34\textwidth]{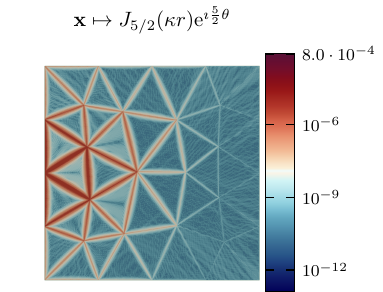}
    \hspace{-20pt}
    \includegraphics[width=.34\textwidth]{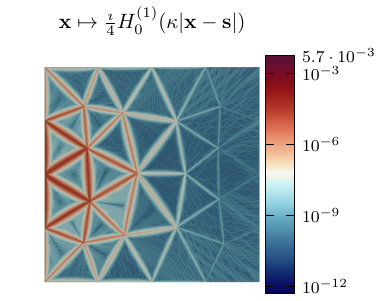}
    \\
    \rotatebox{90}{\qquad $|u-u\TDG|$, EPWs}
    \includegraphics[width=.34\textwidth]{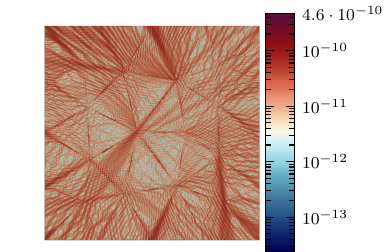}
    \hspace{-20pt}
    \includegraphics[width=.34\textwidth]{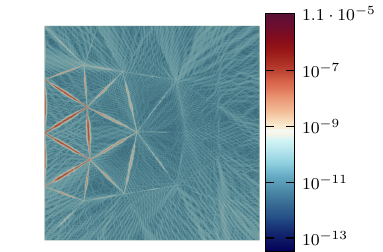}
    \hspace{-20pt}
    \includegraphics[width=.34\textwidth]{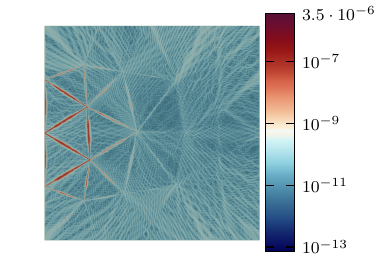}
    \caption{
        Modulus of the pointwise error when using PPWs (top) and EPWs (bottom)
        for the three target solutions, wavenumber $\kappa=512$ and $N_K\trial=1024$ plane waves per element.
    }
    \label{fig:2dplots_err}
\end{figure}

We plot in Figure~\ref{fig:vsP} the relative $H^1_\kappa$-error \eqref{eq:H1k} as a function of the number of degrees of freedom $N^{\text{trial}}$ for the
three target functions considered\footnote{Adaptive cubature rules provided by the \texttt{Julia} package \texttt{HAdaptiveIntegration.jl} are used to compute the error norms.}.
For the Trefftz-DG formulation with PPWs or EPWs, the convergence is obtained by increasing the number of plane waves in each cell from $N_K\trial=4$ to $N_K\trial=1024$ (the mesh is fixed).
The pointwise error is represented for both plane-wave spaces in Figure~\ref{fig:2dplots_err} for the largest approximation space investigated, and wavenumber $\kappa=512$.
As a point of reference, we also report results obtained for a standard conforming Galerkin method using $\mathbb{P}_{p}$-Lagrange finite elements\footnote{The FEM implementation is provided by the \texttt{Julia} package~\cite{Badia2020} \texttt{Gridap.jl}.} applied to the formulation~\eqref{eq:var}, for polynomial degree $p \in\{1,2,4,8\}$\footnote{Approximation using larger polynomial degrees were numerically unstable.}.
For the FEM, the convergence is obtained by refining the mesh.
Earlier work comparing polynomial and PPW based methods is~\cite{Lieu2016}.

We observe that for $\kappa=64$ and $512$, both kinds of plane-wave spaces
reach several orders of accuracy more than polynomials, at equal numbers of
DOFs.
However, PPW convergence stalls at some point, as expected from
Theorem~\ref{thm:PPW}, while the EPW error keeps decreasing in $N\trial$.
For singular and near-singular solutions (center and right plots),
polynomial-FEM convergence rates degrade, PPW convergence stalls at higher
error values, while EPWs can represent well the singularities and converge
effectively.

Only at low-wavenumber ($\kappa=8$), degree-8 FEM approximates the smooth solution slightly more efficiently than PPWs and EPWs.
Indeed, plane-wave based methods are relevant for mid to high-frequency problems.
The approximation spaces can be tuned to better cope with the low-frequency regime, see Remark~\ref{rem:cparameter}.
For all methods, the onset of convergence is delayed for larger wavenumbers:
this can be explained by the increase in the number of propagative modes in the
solution, which is linear in \(\kappa\) (in 2D).

\subsubsection{Wavenumber dependence}\label{s:Wavenumber}
\begin{figure}[pos=phtb]
    \centering
    \includegraphics[width=\textwidth]{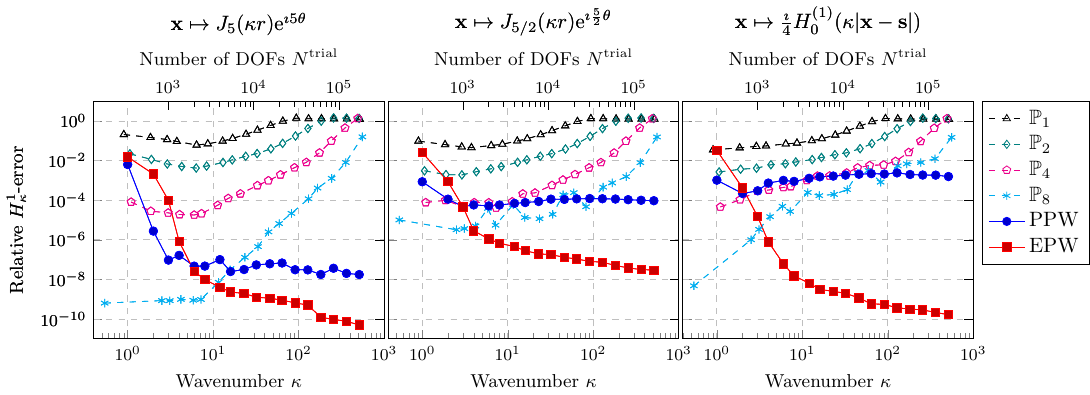}
    \caption{Wavenumber dependence analysis (\S~\ref{s:Wavenumber}).
        Trefftz-DG approximation on an unstructured mesh of the unit
        square with $42$ cells; $\mathbb{P}_{p}$-FEM approximation obtained
        from $h$-refinement for fixed polynomial degree $p$.
        Fixed ratio $N^{\text{trial}}/\kappa=336$ between DOF number and wavenumber.
    }
    \label{fig:vsk}
\end{figure}

For the same configuration, we report in Figure~\ref{fig:vsk} the relative $H^1_\kappa$-errors plotted against the wavenumber, which ranges from $\kappa=1$ to $\kappa=512$.
The number of degrees of freedom $N^{\text{trial}}$ is chosen to be proportional to the wavenumber $\kappa$: 
for both Trefftz-DG and FEM, all the results are obtained for a fixed ratio
$N^{\text{trial}}/\kappa = 336$, meaning $N_K\trial=8\kappa$ plane waves per triangle in the Trefftz-DG.

This experiments demonstrates that a linear-in-$\kappa$ number of plane-wave basis functions on a fixed mesh is enough to preserve a given accuracy at large wavenumbers.
The situation is even more favorable for EPWs, as the errors decreases in $\kappa$ for all target functions.

In contrast, the FEM requires that the number of degrees of freedom used increases at least quadratically (in 2D) with the wavenumber, since the mesh needs to be refined in each direction to capture the oscillations of the solution.
Besides, the pollution effect worsens this requirement, as more degrees of freedom per wavelength are necessary to maintain constant accuracy when the wavenumber increases~\cite{Melenk2011}.
As expected, even though for small wavenumbers ($\kappa<10$) large degree polynomials ($p=8$) can be more accurate than plane-waves, we see that the FEM approximations quickly deteriorate with the wavenumber.

Even if the FEM were used in purely $p$-convergence regime, i.e.\ on a fixed mesh, with linear-in-$\kappa$ DOFs one cannot expect to maintain a given accuracy.
Indeed, the theory in \cite{Melenk2011} and related papers ensures FEM well-posedness and quasi-optimality for a class of Helmholtz BVPs if the ratio $\kappa h/p$ is sufficiently small \cite[Thm.~5.8]{Melenk2011}: for fixed mesh size $h$, this requires a linear growth of the polynomial degree $p$ with $\kappa$, thus a quadratic (in 2D) growth of the DOF number.

\subsubsection{Scattering problems}\label{s:Scattering}

We first consider the scattering of an incident plane wave
\(u_{\mathrm i}(\mathbf{x}) := \re^{\imath \kappa \mathbf{d} \cdot \mathbf{x}}\)
for \(\mathbf{d} = (\frac12,-\frac{\sqrt3}2)\) and wavenumber \(\kappa=16\) by a sound-soft (i.e.\ Dirichlet) non-convex
scatterer of diameter \(2\).
The UWVF formulation in the total field features a non-homogeneous Robin
boundary condition on a truncation boundary of diameter \(4\) surrounding the
obstacle.
The mesh contains 65 triangles.
Since the solution to this problem is not known analytically, we use as
reference solution the EPW approximation with twice as many waves as the
largest approximation space.
This test case is more challenging because of the presence of the cavity and
the corner singularities at each vertex of the polygonal scatterer.

\begin{figure}[pos=htbp]
    \centering
    \begin{subfigure}[b]{0.45\textwidth}
        \centering
        \includegraphics[width=\textwidth]{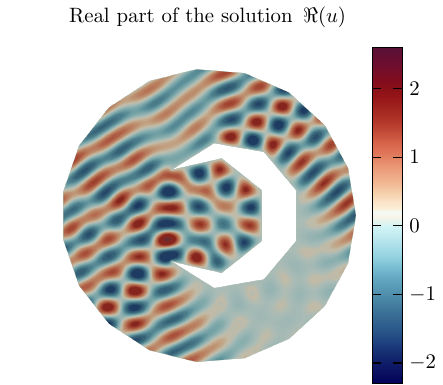}
    \end{subfigure}\qquad
    \begin{subfigure}[b]{0.45\textwidth}
        \centering
        \includegraphics[width=\textwidth]{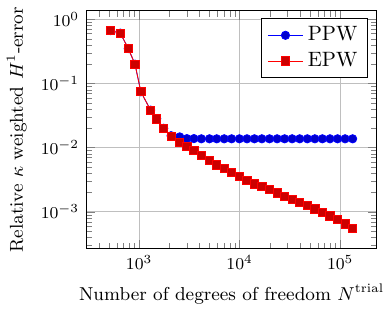}
    \end{subfigure}
    \begin{subfigure}[b]{0.49\textwidth}
        \centering
        \includegraphics[width=\textwidth]{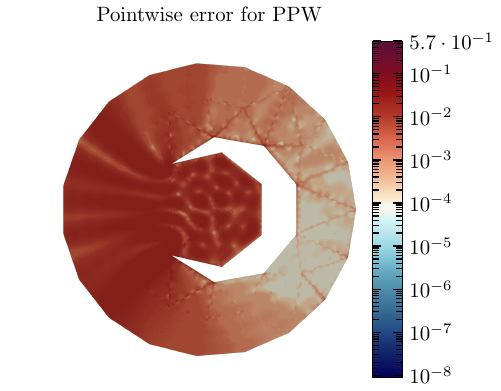}
    \end{subfigure}
    \begin{subfigure}[b]{0.49\textwidth}
        \centering
        \includegraphics[width=\textwidth]{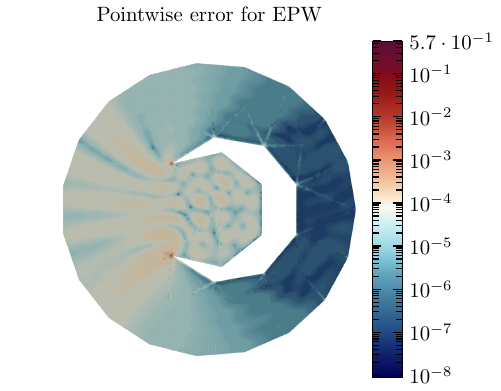}
    \end{subfigure}
    \caption{First scattering problem in \S~\ref{s:Scattering} with $\kappa=16$:
           \(\Re({u})\) (top left),
           convergence history (top right),
           and pointwise error for PPWs (bottom left) and EPWs (bottom right) with $N_K\trial=2048$ plane waves per element and $65$ triangles.
    }
    \label{fig:scattering}
\end{figure}

Figure~\ref{fig:scattering} reports the real part of the solution, the
convergence history of the relative \(H^{1}_{\kappa}\)-error
with respect to the number of degrees of freedom and the pointwise error in the
domain (for the largest approximation space, $N_K\trial=2048$ in each cell) when using
either PPWs or EPWs.
Again, we observe that the convergence of the UWVF using PPWs stagnates whereas
EPWs yield much better accuracy.

\begin{figure}[pos=htbp]
    \centering
    \begin{subfigure}[b]{0.49\textwidth}
        \centering
        \includegraphics[width=\textwidth,trim={60 0 20 0},clip]{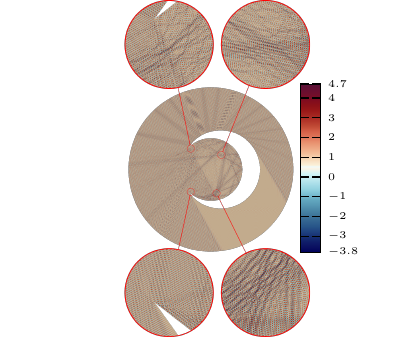}
    \end{subfigure}
    \begin{subfigure}[b]{0.49\textwidth}
        \centering
        \includegraphics[width=\textwidth,trim={60 0 20 0},clip]{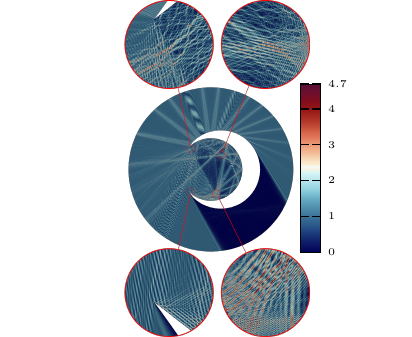}
    \end{subfigure}
    \caption{Second scattering problem in \S~\ref{s:Scattering} with $\kappa=1024$, outer radius $\pi$, $N_K\trial=512$ plane waves per element, $2309$ triangles, from $15$ to $42$ wavelengths per mesh edge: real part \(\Re({u})\) (left) and absolute value \(|u|\) (right) of the total field.
    The red circles contain magnified portions of the domain.
    The reflections on the sides of the polygonal scatterer are clearly visible on the modulus of the solution.
    Aliasing patterns are due to the low resolution image; higher resolution versions are available on the code repository.
    }
    \label{fig:scattering_big}
\end{figure}

Finally, we report in Figure~\ref{fig:scattering_big} the total field approximated with EPWs for wavenumber \(\kappa=1024\) and for a polygonal obstacle with a similar geometry inside a disk of radius \(\pi\), so that the computational domain spans 1024 wavelengths.
There are \(N_K\trial=512\) plane waves in each of the \(2309\) cells of the mesh, totaling \(N\trial=1\,182\,208\) degrees of freedom.
The mesh edges are between $15$ to $42$ wavelengths long.
The regularized SVD threshold parameter \(\epsilon\) and the GMRES stopping criteria are set to \(10^{-8}\).
Thanks to the exact computation of all the integrals involved (see Remark~\ref{rem:quadrature}), the Galerkin system, including the elementwise SVD described in \S~\ref{s:SVD}, can be assembled in $1$min$44$s on a node consisting of two Cascade Lake Intel Xeon 5218, 16 cores @2.4GHz, hence totalizing 64 parallel threads with hyperthreading.
Solving the linear system~\eqref{eq:LSEred} took 2426 GMRES iterations, which
amounts to $1$h$46$min of computing time.
The numerical solution has been compared against a boundary element method, showing that it is accurate
except from the spurious reflections introduced by the Robin truncation.

%====================================================================================

\subsection{Trefftz-DG method in 3D}
\label{s:Num3D}

We study the approximation of two BVPs in 3D, following the same setup used in 2D.
The right-hand side entries and the $H^1_\kappa(\Omega)$ error norms are computed with tensor Gauss--Legendre rules mapped to simplices by the Duffy transformation on uniformly refined elements.

\subsubsection{Fundamental solution}
We next consider as target function the fundamental solution $u(\bx)=\frac{\mathrm e^{\imath k|\bx-\mathbf s|}}{4\pi|\bx-\mathbf s|}$ of the Helmholtz equation, with singularity $\mathbf s$ at distance half wavelength from the center of a face of $\Omega$, as in \S~\ref{s:NumericsApprox}.
The domain $\Omega=(0,1)^3$ is divided into $8$ cubes of side $1/2$, each split into $6$ tetrahedra, for a total of $48$ cells.
For $\kappa=16$, we impose on $\deO$ the non-homogeneous Robin boundary condition satisfied by the fundamental solution centered at a point outside $\Omega$, at distance half a wavelength from the center of a face.

\begin{figure}[pos=htbp]
\centering
\includegraphics[width=\linewidth]{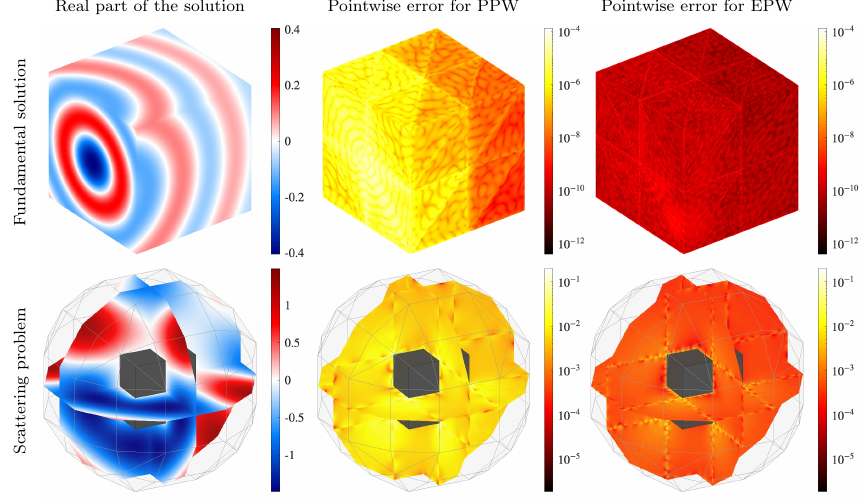}
\caption{Top: fundamental solution in the unit cube $\Omega=(0,1)^3$, plotted
    on $\partial\Omega$ ($\kappa=16$) with $N_K\trial=2048$.
    Bottom: scattering by the cube $D=[-1,1]^3$, plotted on $\{xyz=0\}$
    ($\kappa=2$) with $N_K\trial=1024$.
    Left: real part of the (reference) solution; center and right: pointwise
    errors with PPWs and EPWs.}
\label{fig:3Dplots}
\end{figure}

\begin{figure}[pos=htbp]
\centering
\includegraphics{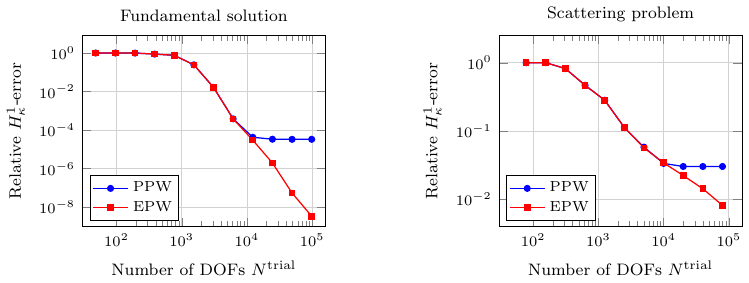}
\caption{Relative $H^1_\kappa$-errors for the fundamental solution (left) and for the 3D scattering problem (right).}
\label{fig:conv3D}
\end{figure}

Figure~\ref{fig:3Dplots} (top) shows the real part of the solution and the pointwise errors of the PPW and EPW approximations with $N_K\trial=2048$ on $\deO$.
The corresponding convergence of the relative $H^1_\kappa$ error is reported in Figure~\ref{fig:conv3D} (left).
For $N_K\trial\le P\prop=192$, the sampling recipe of \S~\ref{s:Recipe} generates only PPWs, and the two approximations coincide.
Beyond this value, the PPW error stagnates at about $3\cdot10^{-5}$, while the EPW error keeps decreasing down to about $3\cdot10^{-9}$.

\subsubsection{Scattering problem}
We consider the scattering of the incident plane wave \(u_{\mathrm i}(\mathbf{x}) := \mathrm{e}^{\imath \kappa \mathbf{d} \cdot \mathbf{x}}\) for \(\mathbf{d}=(1,1,1)/\sqrt3\) and wavenumber \(\kappa=2\) by the sound-soft (i.e.\ Dirichlet) cube $D=[-1,1]^3$.
The computational domain is $\Omega=B\setminus D$, where $B$ is a polyhedron with all its boundary vertices on the sphere of radius $\sqrt{11}$.
It is meshed with $78$ cells: $6$ cubes attached to the faces of $D$, $24$ triangular prisms along its edges and $48$ tetrahedra at its vertices.
The UWVF formulation in the total field features a homogeneous Dirichlet boundary condition on $\partial D$ and a non-homogeneous Robin boundary condition on $\partial B$, with data computed from $u_{\mathrm i}$, so that the scattered field $u-u_{\mathrm i}$ satisfies a homogeneous Robin condition on $\partial B$ which approximates the Sommerfeld radiation condition.
As in 2D, the reference solution is the EPW approximation with twice as many waves as the largest approximation space, here $N_K\trial=2^{11}=2048$.

Figure~\ref{fig:3Dplots} (bottom) shows the real part of the reference solution and the pointwise errors of the PPW and EPW approximations with $N_K\trial=1024$ on the union of the coordinate planes $\{xyz=0\}$.
The convergence history in Figure~\ref{fig:conv3D} (right) shows that the PPW error stagnates at about $3\cdot10^{-2}$, whereas the EPW error keeps decreasing down to about $8\cdot10^{-3}$.

%===================================================================================================

\section{Partition of unity method}\label{s:PUM}

The EPW approximation sets of \S~\ref{s:Recipe} are not tied to the Trefftz-DG and UWVF formulations of \S~\ref{s:Galerkin}: they can be used in any discretization of the BVP \eqref{eq:BVP} that relies on local Helmholtz solutions such as those reviewed in \cite{TrefftzSurvey}.
In this section we consider the Partition of unity method (PUM), first developed in \cite{Melenk1996,Babuska1997}.
Unlike the Trefftz-DG and the UWVF, the PUM is a conforming Galerkin method in $H^1(\Omega)$: the discrete functions are continuous across element interfaces, but they are no longer elementwise solutions of the Helmholtz equation.

\subsection{Discretization}

Let $\{\psi_j\}_{j=1}^J\subset W^{1,\infty}(\Omega)$ be a partition of unity of $\Omega$, i.e.\ $\sum_{j=1}^J\psi_j=1$ in $\Omega$, and let $\Omega_j$ be the interior of $\mathrm{supp}\,\psi_j$.
Typical choices are piecewise-linear hat functions on simplicial meshes and piecewise-bilinear hats on quadrilateral meshes, in which cases $\Omega_j$ is the patch of the elements sharing the $j$-th vertex.
On each patch $\Omega_j$, we select $P$ parameters $\mathbf{y}_{j,1},\dots,\mathbf{y}_{j,P}\in Y$ with the recipe of \S~\ref{s:Recipe}--\ref{s:Sampling} applied with $K=\Omega_j$, and define the PUM basis functions and the corresponding discrete space as
\begin{equation}\label{eq:PUMspace}
\Phi_{j,p}:=\psi_j\,\frac{\PW_{\mathbf{y}_{j,p}}}{\|\PW_{\mathbf{y}_{j,p}}\|_{L^\infty(\Omega_j)}},\qquad
U_h:=\mathrm{span}\big\{\Phi_{j,p}:\ j=1,\dots,J,\ p=1,\dots,P\big\}\subset H^1(\Omega).
\end{equation}
For simplicity, we assume that $\GD=\emptyset$, so that $\deO=\GN\cup\GR$, with $\GR$ of positive measure.
Non-homogeneous essential boundary conditions are not straightforward to impose in the PUM, since the local approximation spaces do not satisfy them in general; they can be enforced with Lagrange multipliers or by penalization; see \cite[\S6]{Babuska1997}.
Under this assumption, the PUM for the BVP \eqref{eq:BVP} with $\mu=\nu=1$ reads:
\begin{equation*}
\text{find } \ u_{\rm PUM}\in U_h \ \text{ such that } \
\calA(u_{\rm PUM},v_h)=\calL(v_h) \quad \forall v_h\in U_h,
\end{equation*}
i.e.\ the Galerkin discretization of \eqref{eq:var}, where $H^1_{{\rm D},g}(\Omega)=H^1_{{\rm D},0}(\Omega)=H^1(\Omega)$.
Under mild assumptions, the approximation error in $U_h$ is controlled by the best-approximation errors in the local spaces $T_P(\Omega_j)$ defined as in \eqref{eq:EPW_space}; see \cite[Thm.~2.1]{Melenk1996}.
Hence, the approximation properties of EPWs discussed in \S~\ref{s:NumericsApprox} carry over to the PUM, and so does the instability of PPWs described in Theorem~\ref{thm:PPW}.
Vertex patches are convex for interior vertices of sufficiently regular meshes (e.g.\ non-obtuse triangulations), but not in general, for instance at vertices lying on non-convex parts of $\deO$; in view of Remark~\ref{rem:Convex}, the local EPW sets may then be less effective.

To cope with the ill-conditioning of plane-wave bases, we use oversampling and truncated SVD, as for the regularized projection in \S~\ref{s:NumericsApprox}.
The trial functions $\Phi_{j,p}\trial$ are the basis functions in \eqref{eq:PUMspace} with $P=P\trial$ for some $P\trial$, and the test functions $\Phi_{i,q}\test$ are defined in the same way with
$P=P\test:=2P\trial$.
We assemble the rectangular matrix $\mathbf{A}\in\IC^{JP\test\times JP\trial}$ and the vector $\bb\in\IC^{JP\test}$ with entries $A_{(i,q),(j,p)}:=\calA(\Phi_{j,p}\trial,\Phi_{i,q}\test)$ and $b_{(i,q)}:=\calL(\Phi_{i,q}\test)$, and approximate the least-squares solution of $\mathbf{A}\bu=\bb$ by truncated SVD with $\epsilon=10^{-14}$; QR factorization with Tikhonov regularization can be used instead \cite{BaBeDiTo2021}.
Unlike the matrix $\mD$ of \S~\ref{s:SVD}, the matrix $\mathbf{A}$ is not block-diagonal, and we apply the truncated SVD to the whole matrix rather than elementwise. 
Since the functions $\psi_j$ are piecewise polynomial, the entries of $\mathbf{A}$ involve products of polynomials and exponentials, and can be computed in closed form with the formulas of \cite{Gabard2009}.

\subsection{Numerical results}

\begin{figure}[pos=htbp]
\centering
\includegraphics{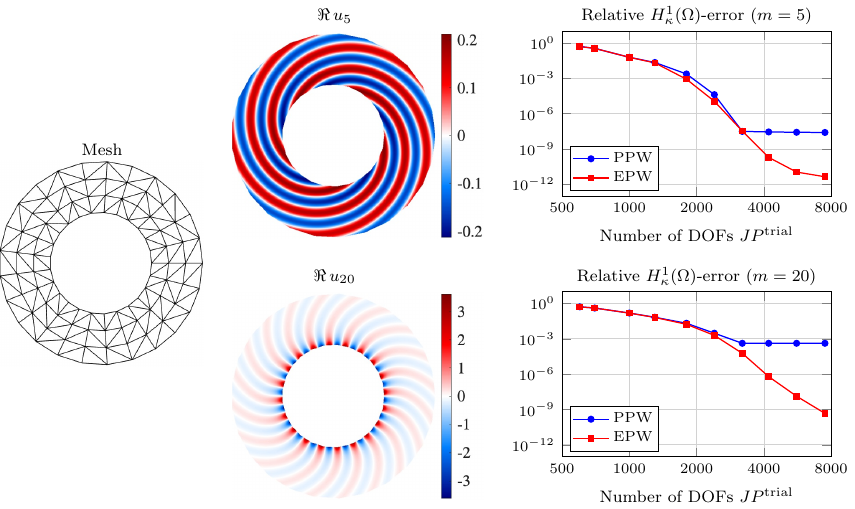}
\caption{PUM for the spinning waves \eqref{eq:spinning} on the annulus $\Omega$ ($\kappa=15$).
Left: Mesh.
Centre: Real part of $u_5$ (top) and $u_{20}$ (bottom).
Right: $H^1_\kappa(\Omega)$-relative error of the PUM with PPWs and EPWs as a function of the DOF number $JP\trial$, for $m=5$ (top) and $m=20$ (bottom).}
\label{fig:PUM}
\end{figure}

We choose $\kappa=15$ and $\Omega$ a polygonal approximation of the annulus
$\{\bx\in\IR^2:1<|\bx|<2\}$ (Figure~\ref{fig:PUM}).
We impose on $\deO$ the non-homogeneous Robin boundary condition satisfied by one of the two spinning waves
\begin{equation}\label{eq:spinning}
u_m(r,\theta):=H^{(1)}_m(\kappa r)\mathrm{e}^{\imath m\theta},
\qquad m\in\{5,20\},
\end{equation}
where $(r,\theta)$ are polar coordinates and $H^{(1)}_m$ is the Hankel function of the first kind \cite[eq.~(10.2.5)]{DLMF}.
This test case was used in \cite{Lieu2016}\footnote{With the opposite time-harmonic convention, i.e.\ for the complex conjugate of $u_m$.} to compare high-order polynomial methods with the PPW-based discontinuous Galerkin method of \cite{Gabard2007}.
There, it was observed that, for $m>\kappa$, PPWs struggle to capture the rapid decay of $u_m$ near the inner boundary, resulting in slow convergence \cite[\S5.2]{Lieu2016}.
Indeed, the evanescent components of $u_m$ become more significant as $m$ increases: they are milder for $u_5$, while for $u_{20}$ they dominate near the inner boundary.
The partition of unity consists of the hat functions of the triangular mesh in Figure~\ref{fig:PUM}, with $J=100$ vertices and mesh size comparable to the wavelength.
In this example we observe more accurate numerical results for an oversampling factor larger than that used with the Trefftz DG (namely 2 instead of 1.1).

Figure~\ref{fig:PUM} shows that for small $P\trial$ the recipe of \S~\ref{s:Recipe} generates almost only PPWs, and the two approximations essentially coincide.
For larger $P\trial$, the PPW error stagnates, consistently with Theorem~\ref{thm:PPW}, while the EPW error keeps decreasing, by about four and six additional orders of magnitude for $m=5$ and $m=20$, respectively.
This holds even though the patches near the inner boundary, where $u_{20}$ is concentrated, are not convex.
Hence, also in the context of the PUM, EPWs clearly outperform PPWs, especially for solutions with strong evanescent components.

%==============================================================================================
\section{Future developments}

So far, the use of plane-wave based Trefftz methods was constrained by their instability.
We believe that a careful selection of bases made of PPWs and EPWs, together with matrix regularization, is the key to make Trefftz methods a viable and effective choice for solving general high-frequency time-harmonic wave problems.

The method presented here might be extended and improved in several directions:
\begin{itemize}
\item While the plane-wave selection recipe of \S~\ref{s:Recipe} is motivated by the asymptotic analysis in \cite[\S~3]{GalantePhD}, a rigorous analysis of stability and convergence properties of the spaces $T_P(K)$ is still missing.

\item The local plane-wave discrete space $T_P(K)$ in \eqref{eq:EPW_space} could take into account the shape of the element $K$ and its position in the BVP domain $\Omega$.
    For instance, in Figure~\ref{fig:4x3_2D} we observe that the error is largest along the (longest) sides of the triangle $K$: distributing more EPWs in directions aligned to the sides might reduce the error and the space dimension $P$.
    The integral representation in \cite[Thm.~4.4.5 and \S~7]{GalantePhD} may be a key tool to this purpose.

\item The proposed recipe relies on element convexity (see Remark~\ref{rem:Convex}), new ideas are needed for stable approximations on more general elements.

\item A classical generalization of the UWVF formulation relies on non-local
    impedance operators~\cite{Collino2000}, which could be combined with the
    proposed discretization.

\item Efficient solvers for the linear system~\eqref{eq:LSEred}
    (or~\eqref{eq:LSEreg}) are needed to tackle larger problems,
    leveraging for instance on domain decomposition techniques.
    The local SVD regularization in \S~\ref{s:SVD} might be replaced by other
    techniques (e.g.\ Ti\-kho\-nov regularization, QR decomposition); see
    \cite{BaBeDiTo2021,HuybrechsOlteanu2019}.

\item Extensions to more complicated wave propagation problems could be
    considered, such as
    variable coefficients (quasi-Trefftz~\cite{ImbertGerard2017}),
    periodic or unbounded media,
    negative materials,
    elastodynamics,
    electromagnetism,
    \dots
\end{itemize}

\begin{table}[htbp]\centering
\begin{tabular}{|l|l|l|}\hline
$n,\kappa,\omega,c,\imath,\IS^{n-1}$ 
& Space dimension, wavenumber, frequency, wave speed, imaginary unit, sphere 
& \S~\ref{s:IntroTrefftz} 
\\
$\PW_\by,\bd,\bp,\be,\eta,\zeta,\by,Y$ 
& EPW, direction vector, propagation and evanescence parameters 
& \S~\ref{s:EPWs}
\\
$P,T_P(K),\bp_p,\be_p,\eta_p,\zeta_p,\xi_p,\mathcal U$ & DOF budget, EPW space, basis parameters, uniform probability &\S~\ref{s:Recipe}
\\
$L,P\prop,c,\mathcal V(K)$ 
& Fourier truncation level, PPW saturation, tuning parameter, element vertices 
& \S~\ref{s:Recipe}
\\
$\bz_p,z_{p,j},\theta_p,\psi_p,\theta_{p,j}$ 
& Sampled points, components, propagation and evanescence angles &\S~\ref{s:Sampling}
\\
$H^1_\kappa(K),P\test,\Pi_P,\epsilon$ & Weighted $H^1$ space, test space dimension, oblique projection, SVD threshold
& \S~\ref{s:NumericsApprox}
\\
$J_\ell,H^{(1)}_\ell,j_\ell, Y_\ell^m$ & Bessel, Hankel, spherical Bessel functions, spherical harmonics 
& \S~\ref{s:NumericsApprox}
\\
$\Omega,\bn, \mu,\nu, \sigma, Q$
& Computational domain, unit normal, material and boundary coefficients 
&\S~\ref{s:BVP}
\\
$g,\GD,\GN,\GR, H^1_{\mathrm D,g},\calA,\calL$ 
& Boundary datum, boundary components, variational space, bilinear/linear form 
& \S~\ref{s:BVP}
 \\
$\calT,\FI,\bn_K,\mvl{\bullet},\jmp{\bullet}$
& Mesh, inner skeleton, element normal, face average, jump
&\S~\ref{s:TDG}
\\
$T(\calT), \widehat{u_h},\widehat{\mu\nabla u_h},\alpha,\beta,\delta$
& Trefftz space, numerical fluxes, flux parameters
&\S~\ref{s:TDG}
\\
$V_h,\calA\TDG,\calL\TDG,u\TDG$
&Discrete space, Trefftz DG bilinear/linear form and solution
&\S~\ref{s:TDG}
\\
$\Tnorm{\bullet}\TDG,\Tnorm{\bullet}\TDGp, C_c$
&Trefftz DG norms, continuity constant
&\S~\ref{s:TDG}
\\
$\tau,\gamma_\pm^K,\calA\UW,\calL\UW,u\UW$
& UWVF weight, impedance traces, UWVF bilinear/linear form and solution
&\S~\ref{s:UWVF}
\\
$N,\varphi_\ell,\mD,\mC$
& Discrete dimension, basis element, UWVF matrices
&\S~\ref{s:UWVFlse}
\\
$\mI,\bb,\bu$
& Identity matrix, UWVF right-hand side and solution vectors
&\S~\ref{s:UWVFlse}
\\
$V\trial,V\test,V_K\trial,V_K\test$
& Global and local trial and test spaces
& \S~\ref{s:SVD}
\\
$N\trial,N\test,N_K\trial,N_K\test$
& Global and local trial and test spaces dimensions
& \S~\ref{s:SVD}
\\
$\mD_K,\mU_K,\mSigma_K,\mV_K,\varsigma_\ell,\epsilon$
& Matrix block, SVD components, singular value, truncation threshold
& \S~\ref{s:SVD}
\\
$R_K,R,\mU_{K,\epsilon},\mV_{K,\epsilon},\mSigma_{K,\epsilon}$
& Block and global numerical rank, local truncated matrices
& \S~\ref{s:SVD}
\\
$\mU_\epsilon,\mSigma_\epsilon,\mV_\epsilon, \mD_\epsilon^\dagger$
& Global truncated matrices, pseudoinverse
& \S~\ref{s:SVD}
\\
$h, p, \mathbb P_p, u_{\mathrm i}$
& Mesh size, polynomial degree, polynomial space, incident wave
&\S~\ref{s:Num2D}
\\
$\psi_j,J,\Omega_j, \Phi_{j,p}, U_h, u_{\mathrm{PUM}}$
& Partition of unity, dimension, patches, basis element, PUM space and solution
& \S~\ref{s:PUM}
\\\hline
\end{tabular}
\caption{Notation used in the paper.}
\label{t:Notation}
\end{table}

\printcredits
\bibliographystyle{model1-num-names}
\bibliography{biblio}
\end{document}